%% file: main.tex
\documentclass[pdflatex,sn-mathphys-num]{sn-jnl}
\usepackage{amsmath,amssymb,mathtools,mathrsfs,amsfonts,amsthm}
\usepackage{microtype}
\usepackage{enumitem}
\usepackage{booktabs}
\usepackage{graphicx}
\usepackage{float}
\usepackage{subcaption}
\usepackage{pgfplots}
\usepgfplotslibrary{groupplots}
\pgfplotsset{compat=1.18}
\usepackage{placeins}
\usepackage[T1]{fontenc}
\usepackage{xcolor}
\usepackage{comment}
\usepackage{cleveref}

\usepackage{hyperref}
\setkeys{Gin}{draft=false}

\hypersetup{
    colorlinks=true,       %
    linkcolor=blue,        %
    filecolor=magenta,     %
    urlcolor=cyan,         %
    citecolor=green,       %
    pdftitle={Your Title}, %
    pdfpagemode=FullScreen,%
}
\newtheorem{remark}{Remark}

\newcommand{\RR}{\mathbb{R}}

\newcommand{\cM}{\mathfrak{M}}
\newcommand{\scrR}{\mathscr{R}}

\begin{document}
\title[A Continuum Runge--Kutta--Semi-Lagrangian Framework]{A Continuum Runge--Kutta--Semi-Lagrangian Framework for Coupled Eulerian--Kinetic Models}
\author*[1]{\fnm{William} \sur{Barham}}\email{wbarham@lanl.gov}

\author[1]{\fnm{Ben S.} \sur{Southworth}}\email{southworth@lanl.gov}

\author[1]{\fnm{Andrew C.} \sur{Denig}}\email{adenig@lanl.gov}

\affil[1]{\orgname{Theoretical Division, Los Alamos National Laboratory}, \orgaddress{\city{Los Alamos}, \postcode{87545}, \state{NM}, \country{USA}}}

\abstract{
Semi-Lagrangian and Eulerian methods are natural numerical frameworks for kinetic and fluid transport, respectively, but coupling them within a unified high-order temporal discretization remains challenging, particularly in the presence of stiff nonlinear collisions. We address this challenge by recasting the kinetic equation as a continuously-indexed system of ordinary differential equations for the characteristic map and Lagrangian kinetic density and applying a single nonlinearly partitioned Runge--Kutta (NPRK) method to the resulting system together with the Eulerian fluid state. Kinetic quadrature closes the continuum stage equations. This construction yields efficient higher-order time integrators and same-stage embedded error estimators for adaptive time-stepping. We apply the framework to a binary neutral-gas BGK model. Numerical experiments verify the designed temporal and spatial convergence, validate the embedded error estimators and adaptive time stepping, and recover stiff relaxation limits.
}

\maketitle

\section{Introduction}
\label{sec:introduction}

Many physical models couple macroscopic conservation laws with kinetic
equations. Examples include hybrid kinetic plasma 
models~\cite{li-holderied-possanner-sonnendrucker-2024, STANIER2019597,valentini-etal-2007} and radiation
hydrodynamics~\cite{Lowrie_1999, Park2013, jiang-stone-davis-2014}. Numerical formulations
of kinetic models can introduce a coupled macroscopic--kinetic system as
well: micro--macro decompositions evolve macroscopic moments together with a
kinetic remainder~\cite{bennoune-lemou-mieussens-2008, crestetto-crouseilles-lemou-2012, gamba-jin-liu-2019}, while moment-based acceleration
couples a low-order fluid-moment system to a high-order kinetic equation
\cite{taitano-knoll-chacon-reisner-prinja-2014}.
Eulerian finite-volume and finite-difference methods provide well-developed 
discretizations for the macroscopic laws \cite{toro2009,shu2020weno}.
Semi-Lagrangian methods follow kinetic transport along characteristics and can relax
the time-step restriction associated with transporting the full kinetic state on an Eulerian grid
\cite{staniforth-cote-1991, filbet-sonnendrucker-bertrand-2001, cho-boscarino-russo-yun-2021, cho-boscarino-russo-yun-2021-reconstruction}. 
Combining these methods while retaining their respective advantages requires 
coordinating the two subsystems through a common temporal discretization.

High-order time integration is well established for semi-Lagrangian discretizations
of kinetic equations. Implicit Runge--Kutta and BDF integration along characteristics
yields high-order semi-Lagrangian Bhatnagar–Gross–Krook (BGK) schemes that remain stable under stiff
relaxation~\cite{cho-boscarino-russo-yun-2021, groppi-russo-stracquadanio-2016, boscarino-cho-russo-yun-2021}.
Semi-Lagrangian exponential Runge--Kutta integrators~\cite{cai-boscarino-qiu-2021}
and splitting-free characteristic tracing~\cite{cai-guo-qiu-2018, zheng-cai-qiu-qiu-2022}
also reach high order for nonlinear Vlasov transport. For example, the Vlasov--Poisson electric
field is recovered from the kinetic charge density~\cite{cai-boscarino-qiu-2021},
and the BGK equilibrium is constructed from moments of the reconstructed
distribution~\cite{boscarino-cho-russo-yun-2021}. 

In this work, we consider models that couple semi-Lagrangian kinetic transport to a separately
discretized Eulerian macroscopic system. A common approach is operator splitting, which
advances the two subsystems in sequence~\cite{doisneau-arienti-oefelein-2017, CHACON2022110772}.
Hybrid kinetic plasma models similarly use splitting to couple semi-Lagrangian kinetic
updates to fluid or field solvers~\cite{valentini-etal-2007, li-morrison-sonnendrucker-2026}.
These schemes are typically first or second order in time. Splitting introduces an
additional error and can lead to order reduction or loss of accuracy in stiff multiscale
regimes~\cite{jin-1995, knoll-chacon-margolin-mousseau-2003}. Deferred correction can
recover higher-order convergence at the cost of additional correction
sweeps~\cite{christlieb-guo-morton-qiu-2014}. These limitations motivate a common time
discretization for both subsystems.

This work develops a unified Runge-Kutta time discretization framework to advance 
the full coupled system while retaining the natural Eulerian and semi-Lagrangian 
spatial representations. 
To do this, we express the kinetic equation through its characteristic map
and conservative Lagrangian density, which together satisfy a
continuum-indexed system of ordinary differential equations coupled to the
Eulerian state through kinetic moments. We apply a nonlinearly
partitioned Runge--Kutta (NPRK) method to this combined system. 
Because the full state is advanced by one NPRK method
~\cite{buvoli-southworth-nprk,tran-southworth-buvoli-order}, its
formal order and consistency can be analyzed for the coupled discretization
as a whole and embedded low-order methods can be used for adaptive time-stepping.

Several ingredients of this framework have precedents in semi-Lagrangian time
integration. Semi-Lagrangian Runge--Kutta schemes for BGK commonly assemble kinetic
stages at phase-space grid points using data reconstructed along
characteristics~\cite{groppi-russo-stracquadanio-2016,cho-boscarino-groppi-russo-2022}.
A semi-Lagrangian BGK solver and an Eulerian moment subsystem have also been coupled
through a common DIRK tableau~\cite{sands-qiu-hayes-zheng-2026}.
Similar to our framework, numerical integration of the continuum characteristic mapping has been combined with integration of the BGK source along the trajectory~\cite{yin-etal-2026}.
However, we define the Runge--Kutta stages for the coupled Eulerian and continuum kinetic
equations before discretizing kinetic phase space, then use moment quadrature to
select the trajectories needed at each stage. To our knowledge, this is the first
unified Runge--Kutta framework coupling a spatially discretized Eulerian subsystem and the continuum equations for the  kinetic characteristic map and Lagrangian density.

The framework is applied to a binary neutral-gas BGK model \cite{Klingenberg2017},
coupling the macroscopic Euler moments to the kinetic model and using a normalized
species-wise micro--macro representation
\cite{bennoune-lemou-mieussens-2008,jin-shi-2010,gamba-jin-liu-2019}
for reconstruction of the kinetic residual. The residual is expressed relative
to the local Maxwellian in centered, thermally scaled velocity coordinates.
Numerical tests verify expected convergence rates
in both smooth and shocked regimes, demonstrate the effectiveness of the embedded error estimator in
these same regimes, and compare the time-step size chosen by our adaptive method with the linear
Eulerian transport CFL limit of the macroscopic subsystem. While adaptive time-stepping only uses the Eulerian
subsystem for error estimation, so as to avoid a costly error estimate based on the full kinetic 
state, shock-tube problems verify the recovery of the expected profiles in stiffly collisional limits
and the retention of nontrivial kinetic structure at finite collisionality. 

The paper is organized as follows. Section~\ref{sec:model} introduces the
coupled macroscopic and kinetic model and its continuum ODE formulation. 
The NPRK time discretization is developed in Section~\ref{sec:coupled_nprk}.
The particular choice of NPRK methods and adaptive time-stepper used in the 
numerical results is given in Section~\ref{sec:nprk_methods}.
Section~\ref{sec:bgk} introduces the binary neutral-gas BGK model used in 
Section~\ref{sec:results}, and Section~\ref{sec:results} reports the numerical studies. 
We conclude in Section~\ref{sec:conclusions}. Appendix~\ref{app:embedded-nprk3} derives 
an optimized embedded error estimator for the NPRK3[54]-Sa method \cite{buvoli-southworth-nprk}. 
Appendix~\ref{app:formal-error} derives the formal one-step consistency defect of the coupled
Eulerian and semi-Lagrange method derived in this work. Finally, Appendix~\ref{app:eulerian-cfl}
derives the linearized Eulerian transport CFL limits for the NPRK2[42]b and NPRK3[54]-Sa methods \cite{buvoli-southworth-nprk}
when combined with a WENO spatial discretization.

\section{Coupled Eulerian--kinetic model}
\label{sec:model}

\subsection{Continuum model}
\label{sec:continuum-model}

Let $f(t,z)$ be a kinetic density on phase space $z\in\Omega_z\subset\RR^{d_z}$, and $U(t,x)\in\RR^{N_U}$ be an Eulerian macroscopic state on $\Omega_x\subset\RR^{d_x}$ (typically $d_x<d_z$). Further define $M$ as a finite collection of kinetic coupling or closure quantities connecting the macroscopic and kinetic equations. We consider coupled partial integro-differential equations of the form
\begin{subequations}\label{eq:model-eulerian}
\begin{align}
  \partial_t U+\nabla_x\!\cdot\mathcal F(U;M)
  &=\mathcal S_U(U;M),
  \label{eq:model-U-pde}\\
  \partial_t f+\nabla_z\!\cdot\bigl(\mathcal V(U,z;M)f\bigr)
  &=\mathcal Q(U,z,f;M),
  \label{eq:model-f-pde}\\
  M&=\mathfrak M[U;f].
  \label{eq:model-M-eulerian}
\end{align}
\end{subequations}
We assume that $\mathcal Q$ depends locally on the pointwise value of $f$, with any nonlocal dependence on the kinetic fields entering through the finite collection of coupling fields $M=\mathfrak M[U;f]$. The functional $\mathfrak{M}$ is left abstract at this stage and may represent standard kinetic moments or more general nonlocal closure operators. 

Note that, after spatial discretization, the algebraic moment constraint \eqref{eq:model-M-eulerian} induces a system of semi-explicit index-1 differential algebraic equations (DAEs). Throughout this paper, we assume that $M$ is inserted directly into \eqref{eq:model-U-pde} and \eqref{eq:model-f-pde} so that, after spatial discretization, we arrive at a system of ordinary differential equations (ODEs) rather than DAEs.

\subsection{Reduction to a continuum ODE system}
\label{sec:continuum-ode-reduction}

We now introduce a change of variable to our kinetic distribution $f$ to map it onto a Lagrangian frame defined by the velocity field. For every point $\xi\in\Omega_z$, define the characteristic map as the solution of the ODE
\begin{equation}
  \dot Z(t;\xi)=\mathcal V(U,Z;M),
  \qquad\text{where } 
  Z(t_n;\xi)=\xi.
  \label{eq:model-Z}
\end{equation}
For each solution under consideration, assume that $\mathcal V(U(t),\cdot;M(t))$ is continuous in time, continuously differentiable in $z$, and generates unique trajectories on the time interval. Then $Z(t;\cdot)$ is a $C^1$ diffeomorphism from the reference domain onto its image, with inverse given by the reverse flow. Let $A(t;\xi) \coloneqq \partial Z/\partial\xi$ be the deformation gradient and $J(t;\xi)\coloneqq \det(A)$. The initial condition in \eqref{eq:model-Z} gives $A(t_n;\xi)=I$ and $J(t_n;\xi)=1$.
We assume that every point at which $\mathfrak M$ evaluates $f$ lies in
the image of $Z(t;\cdot)$, so that $Z^{-1}$ is defined there.

Introduce the conservative Lagrangian kinetic density defined along solutions of \eqref{eq:model-Z} as
\begin{equation}
  F(t,\xi) \coloneqq J(t;\xi)f\bigl(t,Z(t;\xi)\bigr).
  \label{eq:model-F-def}
\end{equation}
Under this Lagrangian change of variable, the Eulerian moment operator induces a corresponding Lagrangian moment operator
\begin{equation}
    M = \mathcal{M}[U; Z,F,J] \coloneqq \mathfrak{M}\left[U; \left(\frac{F}{J}\right)\circ Z^{-1}\right],
\end{equation}
whose evaluation may involve differential or nonlocal operations.

Now note that $\dot{A}(t;\xi) = \tfrac{\partial}{\partial\xi} \dot{Z} = \nabla_z \mathcal{V} \cdot \tfrac{\partial Z}{\partial\xi} = \nabla_z \mathcal{V}(U(t),Z(t,\xi),M(t)) A(t,\xi)$.
By Jacobi's formula for matrix determinants, 
\begin{equation}
    \dot{J} = J\text{ tr}(A^{-1}\dot{A}) = J\text{ tr}(A^{-1}\nabla_z\mathcal{V}A) = J\text{ tr}(\nabla_z\mathcal{V}) = J \nabla_z\cdot \mathcal{V}.
\end{equation}
Consequently,
\begin{equation*}
  J(t;\xi)=\exp\!\left(\int_{t_n}^{t}
    \nabla_z\!\cdot\mathcal V\bigl(U(s),Z(s;\xi),M(s)\bigr)\,ds\right)>0.
\end{equation*}
Many kinetic models have Hamiltonian characteristics. In canonical
phase-space coordinates, their flow is symplectic, so Liouville's theorem
gives $\nabla_z\cdot\mathcal V=0$ and hence $J=1$. This is the
divergence-free case considered below.
In addition, the material derivative of $f$ takes the form 
$$
    \dot{f} \coloneqq \tfrac{d}{dt} f(t,Z(t,\xi)) = \partial_t f + \dot{Z}\cdot\nabla_z f = \mathcal{Q} - \nabla_z\cdot(\mathcal{V} f) + \mathcal{V}\cdot \nabla_z f = 
    \mathcal{Q} - (\nabla_z\cdot\mathcal{V})f.
$$
It follows that the conservative density satisfies the equation
\begin{equation}
  \dot F
  = \dot{J}f + J\dot{f}
  = J (\nabla_z\cdot \mathcal{V}) f + J(\mathcal{Q} - (\nabla_z\cdot\mathcal{V})f)
  = J\,\mathcal Q\!\left(U,Z,\tfrac{F}{J};M\right).
  \label{eq:model-JF-characteristic}
\end{equation}
where the substitution $f\mapsto F/J$ comes from \eqref{eq:model-F-def} and by assumption of $Q$ being pointwise local in $f$ (wherein we do not induce additional pullback operators from the change of variable).

Collect the continuum state across Eulerian state, characteristic field, and conservative Lagrangian kinetic density as $Y=(U, Z, F, J).$
Assuming $M$ is known, a generic Eulerian spatial discretization for $U$ \eqref{eq:model-U-pde}
yields an ODE $\dot U=\Phi_U(U;M).$
Altogether, after spatial discretization of the Eulerian equation \eqref{eq:model-U-pde} the coupled kinetic-Eulerian equation in \eqref{eq:model-eulerian} is equivalent to the family of ODEs continuously indexed in $\xi$
\begin{equation}
    \dot{Y} =\begin{bmatrix} \dot{U}(t) \\\dot{Z}(t,\xi) \\ \dot{F}(t,\xi) \\ \dot{J}(t,\xi)\end{bmatrix}
    = \begin{bmatrix} \Phi_U(U;M) \\ \mathcal V(U,Z;M) \\ J\,\mathcal Q\!\left(U,Z,\tfrac{F}{J};M\right) \\ J \nabla_z\cdot \mathcal{V} \end{bmatrix}
  \label{eq:infinite-family}
\end{equation}
where
\begin{equation}
    M=\mathcal{M}[U;Z,F,J], \qquad F(t_n;\xi)=f(t_n,\xi), \qquad Z(t_n;\xi)=\xi, \qquad J(t_n;\xi)=1.\label{eq:init-cond}
\end{equation}
Note, if $\mathfrak{M}$ and $\mathcal{M}$ contain derivative terms, \eqref{eq:infinite-family} becomes a set of function-space ODEs, rather than a set of discrete ODEs with a continuous parameterization in $\xi$, but we do not consider such problems further in this paper.
 
\subsection{Special cases}\label{sec:model:cases}

\textbf{Divergence-free characteristic flow:} If $\nabla_z\cdot \mathcal{V} = 0$ and $J(t_n,\xi) = 1$, we have $J = 1$. This arises in standard radiation/neutron transport, BGK, and Vlasov-like kinetic equations, and will be the focus of the remainder of this paper for simplicity. In such cases, we no longer need to include $J$ as an integrated variable in \eqref{eq:infinite-family}.\\
\\
\textbf{Kinetic moment closures:} Now assume $\mathfrak{M}$ denotes a finite set of derivative-free algebraic and integral functionals of $f$. Let $z = (x,\eta)$, where $\eta\in\Omega_\eta$ denotes non-Eulerian kinetic components, such as velocity, angle, energy, etc. In kinetic models of interest, a representative moment integral functional typically integrates over $\eta$, taking the form
\begin{equation}\label{eq:moment-eulerian-gen}
    \mathfrak{M}_\ell[U;f](t,x) \coloneqq \int_{\Omega_\eta} G_\ell(U(t,x),x,\eta,f(t,x,\eta)) d\eta,\qquad \ell=1,...,N_M,
\end{equation}
where $N_M$ is the number of closure components and $\{G_\ell\}$ are
arbitrary local, algebraic, and sufficiently regular functions. In this case,
\eqref{eq:model-F-def} can be expressed in $z = (x,\eta)$ coordinates as
\begin{equation}
  f(t,z) = \frac{F\left(t,Z^{-1}(t,(x,\eta))\right)}{J\left(t,Z^{-1}(t,(x,\eta))\right)}.
  \label{eq:model-F-def-z}
\end{equation}
The integral moments over the kinetic space $\Omega_\eta$ \eqref{eq:moment-eulerian-gen} can then be posed over the natural Eulerian frame as
\begin{equation}\label{eq:moment-lagrangian}
    \mathcal{M}_\ell(U;Z,F,J) \coloneqq \int_{\Omega_\eta} G_\ell\left(U(t,x),x,\eta,\frac{F\left(t,Z^{-1}(t,(x,\eta))\right)}{J\left(t,Z^{-1}(t,(x,\eta))\right)}\right) d\eta.
\end{equation}
This formulation is fundamental later in our semi-Lagrangian formulation of kinetic variables.\footnote{For a full $d_z$-dimensional phase-space integral, changing variables $z=Z(t;\xi)$ instead gives $dz=J(t;\xi)\,d\xi$. Since the moments considered here integrate only over $\Omega_\eta$ at fixed $x$, we retain the natural Eulerian $\eta$-integration.}\\
\\
\textbf{General nonlocal closures:} By assumption here we have assumed any nonlocal coupling in the scattering operator to be captured in $M$, with $\mathcal{Q}$ having only local dependence on $f$. In principle, this is an algorithmic partition. Nonlocal or differential kinetic coupling may be represented through the closure $M$, in which case it is lagged in the NPRK methods considered below and the current-stage characteristic solves remain trajectory-local. For the methods considered here, this requires that the coupling represented through $M$ can be treated explicitly with sufficient stability. Alternatively, such terms may be retained directly in the collision operator $\mathcal Q$, which requires the corresponding operator pullback and generally introduces coupling between current-stage trajectories, but may be preferable when those terms require implicit treatment for stability. We do not explore such formulations in this paper.

\section{Coupled NPRK discretization}
\label{sec:coupled_nprk}

We now develop a partitioned integration framework based on NPRK order conditions for nonlinear two-argument partitions, while incorporating semi-Lagrangian methods for the kinetic equation to integrate $\dot{F}$ and compute \eqref{eq:moment-lagrangian}. For simplicity, we assume $J = 1$ or can be evaluated analytically, and let $Y = (U,Z,F)$.

\subsection{Continuum NPRK discretization}
\label{sec:continuum-nprk}

Define $\widetilde{\scrR}(Y;\xi)$ as the family of ODEs defined by $U,Z$, and $F$ in \eqref{eq:infinite-family}, continuously indexed by Lagrangian reference point $\xi$. Here we consider applying NPRK methods to the integration of the continuum set of ODEs. To do so, we first introduce a two-argument nonlinear partition, following the semi-implicit framework of \cite{Boscarino.2015,Boscarino.2016} and more recently the NPRK framework of \cite{buvoli-southworth-nprk,tran-southworth-buvoli-order}. Specifically, define $\scrR(\widehat Y,\overline Y;\xi)$ of arguments $\widehat{Y} = (\widehat{U},\widehat{Z},\widehat{F})$ and $\overline{Y} = (\overline{U},\overline{Z},\overline{F})$ such that when $Y = \widehat{Y} = \overline{Y}$, we have
\begin{equation}
  \scrR(Y,Y;\xi) = \widetilde{\scrR}(Y;\xi)
  =\bigl(\Phi_U(U;M),\mathcal V(U,Z;M,\xi),J\,\mathcal Q\!\left(U,Z,\tfrac{F}{J};M,\xi\right)\bigr).
  \label{eq:diagonal-consistency}
\end{equation}
Equivalently, the physical evolution is $\dot Y=\scrR(Y,Y;\xi)$ indexed by continuous Lagrangian reference point $\xi$, and the partition specifies how the two NPRK arguments enter the coupled vector field. A simple example of a nonlinear partition is letting $\widetilde{g}(y)=y^2$ and $g(\widehat{y},\overline{y})=\widehat{y}\,\overline{y}$, wherein $g$ is a nonlinear function that is linear in each argument. Section~\ref{sec:sequential-subclass} introduces the sequential affine structure used for the algorithms studied here.

Notationally, let 
$$
    \scrR(\widehat Y,\overline Y;\xi)\coloneqq \left(\scrR_U(\widehat Y,\overline Y),\scrR_Z(\widehat Y,\overline Y;\xi),\scrR_F(\widehat Y,\overline Y;\xi) \right),
$$
with subscripts denoting inner operators for the $U,Z$, and $F$ equation. 
Following Buvoli and Southworth~\cite{buvoli-southworth-nprk}, an $s$-stage
two-argument NPRK method is defined by coefficients $a_{ijk}$ and $b_{ij}$,
\begin{subequations}
\begin{align}
  Y_i
  &=Y^n+\Delta t\sum_{j,k=1}^s a_{ijk}\scrR(Y_j,Y_k),
  \qquad i=1,\ldots,s,
  \label{eq:nprk-stage-global}\\
  Y^{n+1}
  &=Y^n+\Delta t\sum_{i,j=1}^s b_{ij}\scrR(Y_i,Y_j).
  \label{eq:nprk-output-global}
\end{align}
\end{subequations}
At the beginning of a step, we satisfy \eqref{eq:init-cond}. Let $U^n = U(t_n)$, $Z(t_n,\xi)=\xi$, and
$F^n(\xi) = F(t_n,\xi)=f(t_n,\xi)$. Componentwise, one NPRK stage takes the form
\begin{subequations}
\begin{align}
  U_i
  &=U^n+\Delta t\sum_{j,k}a_{ijk}\scrR_U(Y_j,Y_k),
  \label{eq:nprk-U-general}\\
  Z_i(\xi)
  &=\xi+\Delta t\sum_{j,k}a_{ijk}\scrR_Z(Y_j,Y_k;\xi),
  \label{eq:nprk-Z-general}\\
  F_i(\xi)
  &=F^n(\xi)+\Delta t\sum_{j,k}a_{ijk}\scrR_F(Y_j,Y_k;\xi).
  \label{eq:nprk-F-general}
\end{align}
\end{subequations}
NPRK advances the complete state $(U,Z,F)$.  The stage fields $Z_i$ and $F_i$
remain continuum objects indexed by $\xi$.

\subsection{Sequentially coupled NPRK and causal stage structure}
\label{sec:sequential-subclass}

Here we make three assumptions regarding the structure of NPRK methods considered here and the corresponding nonlinear partition of \eqref{eq:infinite-family}.

\textbf{Sequentially coupled NPRK:} First, we restrict ourselves to sequentially coupled NPRK methods \cite{buvoli-southworth-nprk}. Specifically, we assume that $a_{ijk} = 0$ unless $k = j-1$, and similarly $b_{ij} = 0$ unless $j = i-1$. Under these assumptions, the only right-hand side evaluations used in stages or final solutions take the form $\scrR(Y_j,Y_{j-1})$. A stage then takes the simplified form\footnote{In principle one can also include reversed terms $\scrR(Y_{j-1},Y_j)$. The DIMEX condition below excludes these when $Y_j$ is the implicit stage; reversed terms involving completed stages are not used here.}
\begin{equation*}
    Y_i = Y^n + \Delta t\sum_{j=2}^s a_{i,j,j-1}\scrR(Y_j,Y_{j-1}), \qquad i=2,...,s.
\end{equation*}
This is convenient for several reasons. First, it lets us use established NPRK methods that are largely of this form \cite{buvoli-southworth-nprk,southworth-walton-roberts-park-2025}. It also significantly simplifies implementation and minimizes computational cost. Only neighboring stage pairs have to be evaluated within $\scrR$, and these previously constructed right-hand side evaluations are reused in later stages and solution updates. In particular, we can directly store $\scrR(Y_j,Y_{j-1})$ for reuse, rather than storing $\{Y_j\}$ and recomputing all right-hand side evaluations. This is particularly relevant for our semi-Lagrangian formulation, which we introduce in the following subsection.

\textbf{Diagonally implicit-explicit NPRK:} In the context of sequentially coupled NPRK methods, we further restrict our attention to diagonally implicit-explicit methods. In such methods, only the first argument may be implicit in the current stage, while the second argument only contains completed stages. This corresponds to sparsity constraint $a_{ijk}=0$ if $j>i$ or $k\ge i$. Stage equations further simplify to
\begin{subequations}\label{eq:nprk-dimex}
\begin{align}
    Y_i - \Delta t a_{i,i,i-1}\scrR(Y_i,Y_{i-1}) & = H_i , \qquad i=2,...,s,\\
    \text{where} \qquad
    H_i & \coloneqq Y^n + \Delta t\sum_{j=2}^{i-1} a_{i,j,j-1}\scrR(Y_j,Y_{j-1}).
\end{align}
\end{subequations}
Now, stages are decoupled in a causal manner; implicit solves only correspond to the first argument, and the right-hand side history vector $H_i$ being solved against is a summation of previous right-hand side $\scrR$ evaluations on sequential stage pairs.

\textbf{Eulerian--kinetic decoupling:}
Finally, we choose the nonlinear partition so that the coupling moments are evaluated from the second (explicit) NPRK argument.  For
\[
    \widehat Y=(\widehat U,\widehat Z,\widehat F),
    \qquad
    \overline Y=(\overline U,\overline Z,\overline F),
\]
define
\[
\overline M\coloneqq\mathcal M(\overline U;\overline Z,\overline F),
\]
and assume that the implicit dependence of the partition is triangular, where Eulerian subblocks are solved first, followed by the characteristic variables, and then the kinetic density:
\begin{align*}
  \scrR_U(\widehat Y,\overline Y) &=
  \scrR_U(\widehat U;\overline Y,\overline M),
  \\
  \scrR_Z(\widehat Y,\overline Y;\xi) &=
  \scrR_Z(\widehat U,\widehat Z(\xi);
               \overline Y,\overline M),
  \\
  \scrR_F(\widehat Y,\overline Y;\xi) &=
  \scrR_F(\widehat U,\widehat Z(\xi),\widehat F(\xi);
               \overline Y,\overline M).
\end{align*}
The precise placement of lagged coefficients $\overline{Y}$ within each operator is problem dependent and will be discussed in more detail later.

For a sequentially coupled diagonally implicit--explicit stage, $(\widehat Y,\overline Y)=(Y_i,Y_{i-1})$, so the coupling moment data \(M_{i-1}\) are known before stage \(i\) is solved.  The implicit components of the stage can therefore be solved in the causal order
\[
    \{Y_j,M_j\}_{j<i}
    \longrightarrow U_i
    \longrightarrow Z_i
    \longrightarrow F_i
    \longrightarrow M_i.
\]
The newly constructed closure \(M_i\) is not required to solve the current stage; it is formed only after \(Y_i\) has been completed so that it is available as lagged data in the subsequent stage.

\begin{remark}[Linearly implicit]
    In principle one can use the NPRK framework to ensure that each stage in \eqref{eq:nprk-dimex} requires only a \emph{linear} solve, by lagging or linearizing certain instances of the variable. In practice, this requires identifying a linearization that is stable at desired step sizes for the problem of interest. Later we develop a linearly implicit framework for the Boltzmann BGK operator introduced in \Cref{sec:bgk}. 
\end{remark}

\subsection{Semi-Lagrangian realization of sequential NPRK step}
\label{sec:finite-closure}

\begin{figure}[H]
  \centering
  \resizebox{\textwidth}{!}{\input{figures/overall_algorithm.tex}}
  \caption{Data flow for one sequential NPRK step. The upper row shows the stage loop and terminal update; the lower panel expands the quadrature-node kinetic stage solve, with the $Z_i$ and $F_i$ components shown along a representative characteristic. Node-wise solves are independent until the moment reduction in \eqref{eq:stage-closure}.}
  \label{fig:overall-algorithm}
\end{figure}
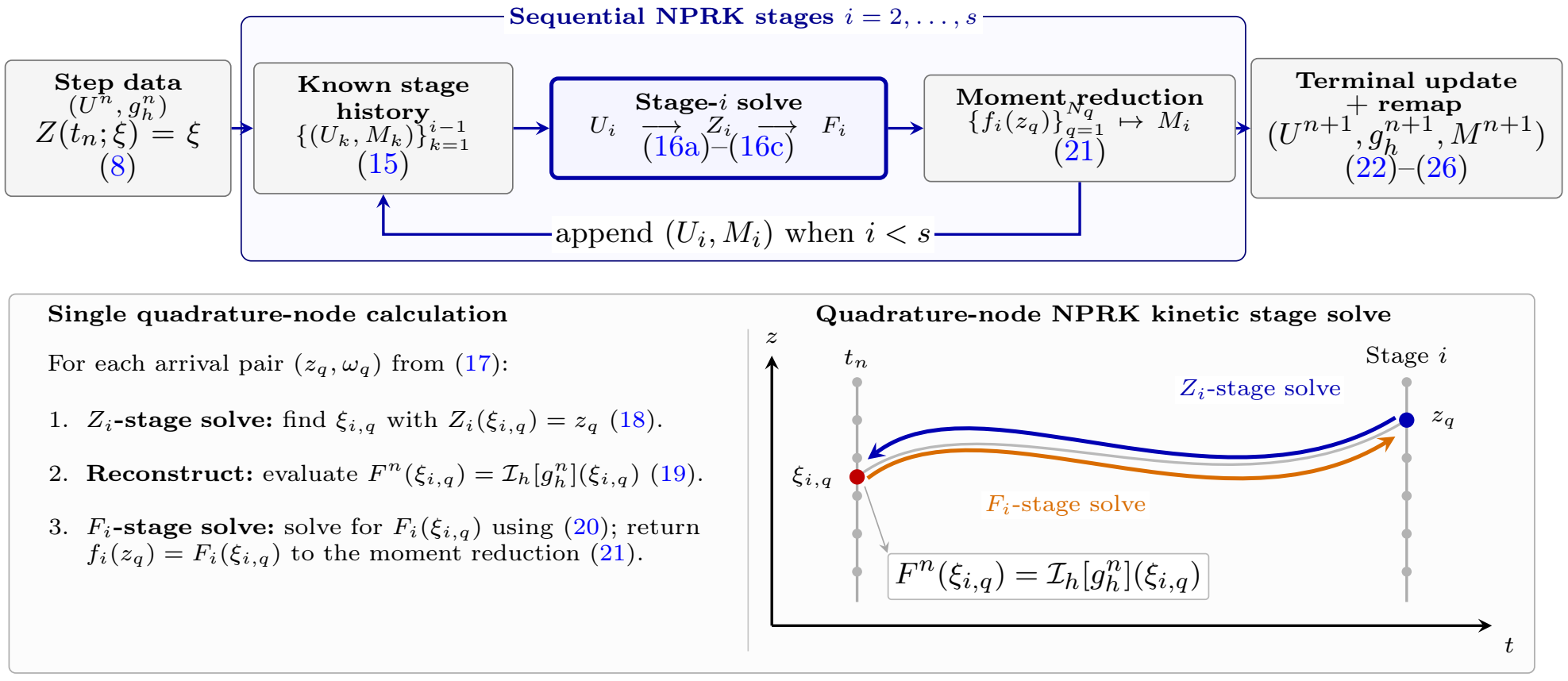

Here we detail each piece of the semi-Lagrangian NPRK step. We now specialize to the case of $J=1$ and standard kinetic integral moment closures (see \Cref{sec:model:cases}). In principle the same steps apply more generally, but for presentation it is easier to specify these parts of the model. Figure~\ref{fig:overall-algorithm} summarizes a single time step.

\textbf{Persistent kinetic representation:}
At the beginning of timestep $n$, the kinetic solution is stored persistently in an Eulerian discrete representation $g_h^n\approx f(t_n,\cdot)$ on the chosen phase-space grid or quadrature representation, in addition to the persistent Eulerian state $U^n$. The characteristic variables $Z$ and $F$ are timestep-local and initialized as in \eqref{eq:init-cond}. These are then evaluated during the NPRK step only along the trajectories required by the stage closures. The initial Lagrangian density at arbitrary points is obtained from the persistent Eulerian state through a reconstruction operator,
\[
F^n(\xi)=\mathcal I_h[g_h^n](\xi).
\]
The stages proceed sequentially, with the inner components of each stage detailed in this section. After the final NPRK update, the kinetic solution is remapped to the Eulerian representation \(g_h^{n+1}\), and the next timestep reinitializes the characteristic map to the identity with $Z(t_{n+1},\xi) = \xi$ and $J(t_{n+1},\xi)=1$.
\\
\\
\noindent
\textbf{Eulerian stage and discrete NPRK:}
The preceding subsection reduces stage $i$ of a sequentially coupled, diagonally implicit--explicit NPRK method to the nonlinear equation in \eqref{eq:nprk-dimex}. Letting $\gamma = a_{i,i,i-1}$ and expanding in terms of variables, this takes the form
\begin{subequations}
\begin{align}
  U_i-\gamma\Delta t \scrR_U(U_i;Y_{i-1},M_{i-1}) & =H_i^U,\label{eq:U-stage-eq}\\
  Z_i(\xi)-\gamma\Delta t\scrR_Z(U_i,Z_i(\xi); Y_{i-1},M_{i-1})& =H_i^Z(\xi),\label{eq:Z-stage-eq}\\
  F_i(\xi)-\gamma\Delta t\scrR_F(U_i,Z_i(\xi), F_i(\xi);Y_{i-1}, M_{i-1}) & =H_i^F(\xi),\label{eq:F-stage-system}
\end{align}
\end{subequations}
where \(H_i\), \(Y_{i-1}\), and the lagged closure \(M_{i-1}\) are known. Due to the triangular Eulerian--kinetic partition included above, the stage can be advanced in the order $U_i\mapsto Z_i\mapsto F_i\mapsto M_i.$ At the continuum level, this defines complete stage fields \(Z_i(\xi)\) and \(F_i(\xi)\).  A finite implementation, however, does not require these fields at every Lagrangian coordinate $\xi$. Thus, we first compute the Eulerian stage \(U_i\).  We then realize the characteristic and kinetic portions of the NPRK stage only along those trajectories required to construct the stage closure \(M_i\).

The key observation is that the newly constructed kinetic stage enters subsequent NPRK stages globally only through the closure $M_i$. Pointwise values of earlier kinetic stages may also appear in $\scrR_F$, depending on the partition of the local scattering operator $\mathcal Q$, but these values are required only along the individual characteristics being evaluated.  Consequently, after solving the Eulerian stage equation for $U_i$, the characteristic and kinetic stage equations need only be evaluated along the finite collection of trajectories required to construct $M_i$. Internally, we emphasize that at stage $i > 1$, previously completed stages are known globally only through $\{U_j,M_j\}_{j<i}$ and stored method data. The continuum fields $Z_i(\xi)$ and $F_i(\xi)$ are not stored. Whenever a new candidate departure point $\xi$ for backtracing and characteristic integration is requested, the necessary earlier stage values at that same $\xi$ are generated recursively from the NPRK stage equations.
\\
\\
\noindent
\textbf{Discrete semi-Lagrangian backtrace:}
Write the phase-space coordinate as \(z=(x,\eta)\), and suppose the closure quantities in \eqref{eq:moment-lagrangian} are approximated using a fixed quadrature rule in the non-Eulerian kinetic variables,
\begin{equation}
  \{\eta_q,\omega_q\}_{q=1}^{N_q},
  \qquad
  z_q=(x,\eta_q)\in\Omega_z .
  \label{eq:stage-quadrature}
\end{equation}
The points $\{z_q\}$ are Eulerian \emph{arrival points}: these are precisely the phase-space locations at which the stage kinetic density $f_i$ must be evaluated in order to construct $M_i$ in \eqref{eq:moment-lagrangian}.  Across a full Eulerian mesh, the same construction is applied at each spatial location $x$, with each Eulerian quadrature point yielding an independent backtrace problem of dimension $d_z$.

To determine the trajectory terminating at $z_q$, recall that the characteristic stage field $Z_i(\xi)$ is defined implicitly by its NPRK stage equation in \eqref{eq:Z-stage-eq}. For a prescribed arrival point $z_q$, the corresponding stage-$i$ departure point $\xi_{i,q}$ is defined by $Z_i(\xi_{i,q})=z_q.$ Plugging into \eqref{eq:Z-stage-eq} yields a discrete nonlinear problem for the departure point $\xi_{i,q}\in\mathbb R^{d_z}$ corresponding to a characteristic backtrace from $z_q$ in the context of the given NPRK method and stage:
\begin{equation}
  H_i^Z(\xi_{i,q})
  + \Delta t\,a_{i,i,i-1}
   \scrR_Z(U_i,z_q; Y_{i-1},M_{i-1})
   = z_q.
  \label{eq:stage-backtrace-residual}
\end{equation}
Within each evaluation of the nonlinear backtrace residual, the preceding characteristic stages are evaluated recursively at the same candidate departure point \(\xi\).  In particular, let
\[
K_j^Z(\xi)
\coloneqq
\scrR_Z\!\left(
U_j,Z_j(\xi);
Y_{j-1}(\xi),M_{j-1}
\right).
\]
Starting from the common timestep origin \(Z_1(\xi)=\xi\), for \(r=2,\ldots,i-1\) we form
\[
H_r^Z(\xi)
=
\xi+
\Delta t\sum_{j=2}^{r-1}
a_{r,j,j-1}K_j^Z(\xi),
\]
and solve
\[
Z_r(\xi)
-\gamma_r\Delta t\,
\scrR_Z\!\left(
U_r,Z_r(\xi);
Y_{r-1}(\xi),M_{r-1}
\right)
=
H_r^Z(\xi),
\qquad
\gamma_r=a_{r,r,r-1}.
\]
Hence the completed Eulerian stages \(U_r\) and closures \(M_{r-1}\) are reused, while the required pointwise characteristic values \(Z_r(\xi)\) are generated on demand along the candidate trajectory.\\
\\
\textbf{Trajectory-local kinetic stage:} 
Recall we let $g_h^n$ denote the stored discrete Eulerian representation of the accepted kinetic state and $\mathcal I_h$ its reconstruction operator.
Once a departure point $\xi_{i,q}$ has been determined, the time-step initial kinetic state is reconstructed at this departure point,
\begin{equation}
  F^n(\xi_{i,q})
  =
  \mathcal I_h[g_h^n](\xi_{i,q}).
  \label{eq:departure-reconstruction}
\end{equation}
Similar to the nonlinear backtracing stage equation in $Z$, we now solve the nonlinear characteristic stage equation in $F$ locally at each $\xi_{i,q}$.
As with the $Z$ equation, the required kinetic stage history is then evaluated recursively at this same Lagrangian coordinate.  Defining
\[
K_j^F(\xi)
\coloneqq
\scrR_F\!\left(
U_j,Z_j(\xi),F_j(\xi);
Y_{j-1}(\xi),M_{j-1}
\right),
\]
for \(r=2,\ldots,i\) we form
\[
H_r^F(\xi)
=
F^n(\xi)
+
\Delta t\sum_{j=2}^{r-1}
a_{r,j,j-1}K_j^F(\xi),
\]
and solve the trajectory-local NPRK stage equation
\begin{equation}
F_r(\xi)
-\gamma_r\Delta t\,
\scrR_F\!\left(
U_r,Z_r(\xi),F_r(\xi);
Y_{r-1}(\xi),M_{r-1}
\right)
=
H_r^F(\xi),
\label{eq:F-stage-eq}
\end{equation}
to eventually construct $F_i(\xi_{i,q})$. The corresponding Eulerian kinetic density at the arrival point is then $f_i(z_q)=F_i(\xi_{i,q})$ (assuming $J=1$). 

Note that simply evaluating the preceding recursion at $\xi=\xi_{i,q}$ produces all previous kinetic stage values required to solve the nonlinear equation for $F_i(\xi_{i,q})$. There is no interpolation between kinetic values associated with different NPRK-stage departure points, ensuring locality of all solves; unlike semi-Lagrangian backtracing, there is no nesting of nonlinear implicit systems. That is, once we have solved for $F_j(\xi_{i,q})$ for $j<i$, we can fully solve the nonlinear system for $F_i(\xi_{i,q})$, in contrast to the semi-Lagrangian backtracing which requires solving previous stage equations \emph{for every nonlinear residual evaluation. }\\
\\
\noindent
\textbf{Stage moment closure:} To finish a stage, the stage closure moment quantities are assembled from the quadrature values,
\begin{equation}
  M_i
  =
  \mathcal M_h\!\left[
    U_i;
    \{z_{q},f_i(z_{q}),\omega_{q}\}_{q=1}^{N_q}
  \right].
  \label{eq:stage-closure}
\end{equation}
Different arrival nodes are independent until this final moment reduction. In the context of kinetic moment closures, this is computed over the natural Eulerian frame as in \eqref{eq:moment-lagrangian}.\\
\\
\textbf{Construct solution at $t_{n+1}$:}
After all stages are complete, the NPRK output similarly defines
\begin{align}
  U^{n+1}
  &=U^n+\Delta t\sum_{i,j}b_{ij}\scrR_U(Y_i,Y_j),
  \label{eq:terminal-U}\\
  Z^{n+1}(\xi)
  &=\xi+\Delta t\sum_{i,j}b_{ij}\scrR_Z(Y_i,Y_j;\xi),
  \label{eq:terminal-Z}\\
  F^L(\xi)
  &=F^n(\xi)+\Delta t\sum_{i,j}b_{ij}\scrR_F(Y_i,Y_j;\xi).
  \label{eq:terminal-F}
\end{align}
The Eulerian update $U^{n+1}$ is a simple summation over previous stage solutions.
For each terminal grid point $z_\ell^h$, we solve for its departure point
$\xi_\ell$ and remap the Lagrangian density to the Eulerian representation:
\begin{equation}
  Z^{n+1}(\xi_\ell)=z_\ell^h,\qquad
  g_h^{n+1}(z_\ell^h)=F^L(\xi_\ell).
  \label{eq:terminal-remap}
\end{equation}
The terminal closure is evaluated as in \eqref{eq:stage-closure}, but at the
updated state:
\begin{equation}
  M^{n+1}=\cM_h(U^{n+1};g_h^{n+1}).
  \label{eq:terminal-closure}
\end{equation}
The trajectory fields are timestep-local:
after acceptance the persistent state is $(U^{n+1},g_h^{n+1})$, and the next
step restarts the characteristic map from the identity.

\subsection{Formal consistency}
\label{sec:formal-consistency}

Let $Y^n$ denote the full continuum state at $t_n$, and let 
$Y^{n+1} = \Phi_{\Delta t}(Y^n)$ denote the solution at $t_{n+1}$, where 
$\Phi_{\Delta t}$ is the exact solution operator. Let $\mathcal N_{\Delta t,h}$
denote the fully-discrete semi-Lagrangian NPRK step.
The one-step consistency defect is
\begin{equation}
  \tau_h^{n+1}
  \coloneqq
  \mathcal N_{\Delta t,h}(Y^n) - Y^{n+1},
  \label{eq:one-step-defect}
\end{equation}
where the difference is computed at each grid point, and we compute the norm of
this error below as a maximum over the gridded errors.

Suppose the spatial grid has uniform spacing $h_x$ and the velocity grid $h_\eta$.
Let the kinetic moments be evaluated by a quadrature rule of order
$q_\eta$, let the Eulerian spatial discretization be order $p_x$, and let
the kinetic state be reconstructed over this mesh with orders $r_\ell$ 
for $\ell \in \{x,\eta\}$. Finally, for an NPRK method of temporal 
order $p$ with tableaux $\{a_{ijk}\}$ and weights $\{b_{ij}\}$, define
\[
  C_{\rm N}:=\max\!\left\{\max_i\sum_{j,k}|a_{ijk}|,
                          \sum_{i,j}|b_{ij}|\right\},
  \qquad
  V_{\ell,\max}:=\sup|\mathcal V_\ell|,
\]
where the supremum is over the exact solution and its NPRK stage states.
Then for smooth solutions, Appendix~\ref{app:formal-error} shows that the 
single-step defect formally satisfies
\begin{equation}
  \|\tau_h^{n+1}\|_{\infty,h}
  \lesssim
  \Delta t^{p+1}
  +\Delta t\bigl(h_x^{p_x}+h_\eta^{q_\eta}\bigr)
  +\sum_{\ell}h_\ell^{r_\ell-1}
    \min\!\bigl(C_{\rm N}V_{\ell,\max}\Delta t,h_\ell\bigr).
  \label{eq:one-step-defect-bound}
\end{equation}
The condition
$\Delta t\le\min_{\ell:V_{\ell,\max}>0}
h_\ell/(C_{\rm N}V_{\ell,\max})$ ensures that each characteristic
displacement is no larger than its mesh spacing, and the reconstruction
term is then bounded by
$C_{\rm N}\Delta t\sum_\ell V_{\ell,\max}h_\ell^{r_\ell-1}$.
The terms in~\eqref{eq:one-step-defect-bound} come from the temporal, Eulerian
spatial, moment-quadrature, and kinetic-reconstruction defects.

\section{Embedded error estimation and concrete NPRK methods}
\label{sec:nprk_methods}

\subsection{Embedded output and adaptive timestep}
\label{sec:adaptive}

Let the principal method have order $p$ and output coefficients $b_{ij}$. An
embedded pair reuses the same stage tensor and replaces the output
coefficients by $\widehat b_{ij}$, producing an order-$\widehat p<p$ solution
\begin{align}
  Y^{n+1}
  &=Y^n+\Delta t\sum_{i,j}b_{ij}\scrR(Y_i,Y_j),
  &
  \widehat Y^{n+1}
  &=Y^n+\Delta t\sum_{i,j}\widehat b_{ij}\scrR(Y_i,Y_j).
  \label{eq:embedded-pair}
\end{align}
The embedded output requires no additional NPRK stages or stage-closure
evaluations. 

For error estimation, let
$\Pi_h\in\mathbb{R}^{N_W\times N}$ project the discrete state onto the
$N_W\leq N$ components used to control the error. As in adaptive moment
methods for thermal radiation transport~\cite{southworth-walton-roberts-park-2025},
we use the Eulerian state $U$ for this projection. This reduces computation
and memory: the embedded output is formed for $U$, rather than also for the
kinetic variables $F$ and $Z$. In our semi-Lagrangian formulation, forming
an embedded kinetic output would require an additional reconstruction of the
terminal kinetic state, whereas the embedded output for $U$ is obtained by
summing stage residuals already available from the principal step.

Write $W=\Pi_hY$ and $\widehat W=\Pi_h\widehat Y$, and group the selected
degrees of freedom into fields $W_k$, one for each species and conserved
component. The scaled error is defined as the maximum of their relative discrete $L^1$
errors:
\begin{equation}
  \varepsilon_n=\max_k
  \frac{\|W_k^{n+1}-\widehat W_k^{n+1}\|_{1,h}}
  {a_{\rm tol}+r_{\rm tol}
    \|\max(|W_k^n|,|W_k^{n+1}|)\|_{1,h}},
  \label{eq:adaptive-error-norm}
\end{equation}
where $\|g\|_{1,h}=\Delta x\sum_i|g_i|$ and the maximum inside the norm
is taken pointwise. Here we use $L^1$ as a more appropriate norm for
problems with shocks and low regularity as considered here. 
For NPRK2[42]b and NPRK3[54]-Sa, the embedded orders are $\widehat p=1$
and $2$, respectively. For the H211b digital filter~\cite{soderlind-2003}, set
$c_n=\varepsilon_n^{-1/(\widehat p+1)}$. Its arctan limiter~\cite{soderlind-wang-2006} 
gives the proposed step ratio
\begin{equation}
  \rho_n=\left(\frac{c_n c_{n-1}}{\widehat\rho_{n-1}}\right)^{1/8},
  \qquad
  \widehat\rho_n=1+\arctan(\rho_n-1),
  \qquad
  \Delta t_{n+1}=\widehat\rho_n\Delta t_n,
  \label{eq:error-step}
\end{equation}
with initial history $c_0=\widehat\rho_0=1$. A trial is accepted when
$\widehat\rho_n\ge0.9$~\cite{ranocha-dalcin-parsani-ketcheson-2022};
otherwise it is retried from the unchanged state using the proposed step.
Rejected trials do not update the filter history. A failed stage computation
(for example, a failed moment normalization) is retried with half the step size.
By default, we use $a_{\rm tol}=10^{-7}$ and $r_{\rm tol}=10^{-4}$. 
The initial time-step is set by the Eulerian transport CFL condition.

\subsection{Second-order method}

We use IMEX--NPRK2[42]b of Buvoli and Southworth
\cite{buvoli-southworth-nprk}.  Define
\begin{equation*}
  \gamma=1-\tfrac1{\sqrt2},\quad
  \alpha=\tfrac{26+3\sqrt2}{42},\quad
  \beta=\tfrac{-20+23\sqrt2}{42},\quad
  \omega_1=\tfrac{16+9\sqrt2}{94},\quad
  \omega_2=\tfrac{78-9\sqrt2}{94}.
\end{equation*}
The 2nd-order method is then given by
\begin{align}
  Y_1&=Y^n,\notag\\
  Y_2&=Y^n+\gamma\Delta t\,\scrR(Y_2,Y_1),\notag\\
  Y_3&=Y^n+\alpha\Delta t\,\scrR(Y_2,Y_1),\notag\\
  Y_4&=Y^n+\Delta t\left[
    \beta\scrR(Y_2,Y_1)+\gamma\scrR(Y_4,Y_3)\right],\notag\\
  Y^{n+1}&=Y^n+\Delta t\left[
    \omega_1\scrR(Y_2,Y_1)+\omega_2\scrR(Y_4,Y_3)\right].
  \label{eq:nprk42b-stages}
\end{align}
A first-order embedded method for this scheme was derived in ~\cite{southworth-walton-roberts-park-2025}, and takes the form
\begin{equation}
  \widehat Y^{n+1}
  =Y^n+\Delta t\left[
    \frac1{15}\scrR(Y_2,Y_1)
    +\frac{14}{15}\scrR(Y_4,Y_3)\right].
  \label{eq:nprk42b-embedded}
\end{equation}
Moment quadrature evaluations are only needed for $M_1=M^n$ and $M_3$; $M_2$ and $M_4$ are not formed.

\subsection{Third-order method}

For higher temporal accuracy we use the stiffly accurate sequentially coupled method IMEX--NPRK3[54]-Sa~\cite{buvoli-southworth-nprk}.  Its stage values satisfy
\begin{align}
  Y_1&=Y^n,\notag\\
  Y_2&=Y^n+\Delta t\,\scrR(Y_2,Y_1),\notag\\
  Y_3&=Y^n+\Delta t\left[
    -\frac23\scrR(Y_2,Y_1)+\frac23\scrR(Y_3,Y_2)\right],\notag\\
  Y_4&=Y^n+\Delta t\left[
    \frac5{12}\scrR(Y_2,Y_1)-\frac5{12}\scrR(Y_3,Y_2)
    +\frac12\scrR(Y_4,Y_3)\right],\notag\\
  Y_{n+1} = Y_5&=Y^n+\Delta t\left[
    -\frac12\scrR(Y_2,Y_1)+\frac16\scrR(Y_3,Y_2)
    +\frac23\scrR(Y_4,Y_3)+\frac23\scrR(Y_5,Y_4)\right].
  \label{eq:nprk354sa}
\end{align}
The second-order NPRK conditions~\cite{tran-southworth-buvoli-order} for these fixed stages leave a one-parameter
family of embedded outputs,
\begin{equation}
  \widehat b(\vartheta)
  =\left(\frac12-\frac32\vartheta,
          \frac12-\frac12\vartheta,
          \vartheta,\vartheta\right).
  \label{eq:nprk354-embedded-family}
\end{equation}
We use the error-quality minimizer
$\vartheta_\star\approx0.10472222$ from Appendix~\ref{app:embedded-nprk3}.
It gives the embedded output
\begin{equation}
  \begin{aligned}
    \widehat Y^{n+1}
    &=Y^n+\Delta t\Bigl[
      0.34291667\,\scrR(Y_2,Y_1)
      +0.44763889\,\scrR(Y_3,Y_2)\\
    &\qquad+0.10472222\,\scrR(Y_4,Y_3)
      +0.10472222\,\scrR(Y_5,Y_4)\Bigr].
  \end{aligned}
  \label{eq:nprk354-embedded}
\end{equation}

\section{Binary neutral-gas BGK realization}
\label{sec:bgk}

We now specialize the mixed Eulerian--Lagrangian formulation to a 
fully kinetic binary BGK gas. The extraction of the moments from 
the kinetic model first determines the $(U,Z,F)$ system, while a
normalized micro--macro representation is used to reconstruct the
kinetic state and evaluate the heat-flux closure.

\subsection{Binary BGK model}
\label{sec:bgk-model}

Consider two nonreacting species $a\in\{1,2\}$ with masses $m_a$ and
distributions $f_a(t,x,v)$.  Their number density, $n_a$, bulk velocity, $u_a$, and temperature, $\theta_a$, are given by
\begin{equation}
  n_a=\int f_a\,dv,
  \qquad
  u_a=\frac{1}{n_a}\int vf_a\,dv,
  \qquad
  \frac12 n_a\theta_a
  =\int\frac{m_a}{2}(v-u_a)^2f_a\,dv,
  \label{eq:bgk-moments}
\end{equation}
with the Maxwellian distribution denoted
\begin{equation}
  \mathcal M_a[n,u,\theta](v)
  =
  n\left(\frac{m_a}{2\pi\theta}\right)^{1/2}
  \exp\!\left[-\frac{m_a(v-u)^2}{2\theta}\right].
  \label{eq:bgk-maxwellian}
\end{equation}
The pressure is given by the ideal gas law: $p_a = n_a\theta_a$.

For $a,b \in \{1,2\}$ and $b\neq a$, the conservative binary BGK model
is defined by
\cite{andries-aoki-perthame,boscarino-cho-groppi-russo}
\begin{equation}
  \partial_t f_a+v\partial_xf_a
  =
  \nu_{aa}(\mathcal M_a-f_a)
  +\nu_{ab}(\mathcal M_a^\times-f_a),
  \qquad
  \mathcal M_a^\times
  =\mathcal M_a[n_a,u_\times,\theta_\times],
  \label{eq:binary-bgk}
\end{equation}
where cross collisions relax towards a common bulk velocity and temperature 
given by 
\begin{equation}
  u_\times=\frac{m_1u_1+m_2u_2}{m_1+m_2},
  \qquad
  \theta_\times
  =\frac{\theta_1+\theta_2}{2}
   +\frac{\mu_{12}}{2}(u_1-u_2)^2,
  \qquad
  \mu_{12}=\frac{m_1m_2}{m_1+m_2}.
  \label{eq:bgk-cross-state}
\end{equation}
To define the collision frequencies, we use the hard-sphere-inspired kernel
\begin{equation}
  K_{ab}
  =
  \sigma_{ab}\sqrt{\frac{8}{\pi}}
  \sqrt{\frac{\theta_a}{m_a}+\frac{\theta_b}{m_b}},
  \qquad
  \sigma_{ab}
  =
  \pi\left(\frac{d_a+d_b}{2}\right)^2,
  \label{eq:bgk-collision-kernel}
\end{equation}
so that the collision frequencies are given by
\begin{equation}
  \nu_{aa}=C_s n_aK_{aa},
  \qquad
  \nu_{ab}=C_x n_bK_{ab},
  \label{eq:bgk-collision-rates}
\end{equation}
where $C_s$ and $C_x$ independently control self and cross relaxation; we write
$C_s=C_x=C$ when a common scale is used.

\paragraph{Moment extraction.}
To cast Eq.~\eqref{eq:binary-bgk} in the form of
Section~\ref{sec:model}, define
\begin{equation}
  U_a=
  \begin{pmatrix}
    n_a\\
    m_an_au_a\\
    E_a
  \end{pmatrix},
  \qquad
  E_a=\frac12m_an_au_a^2+\frac12p_a.
  \label{eq:bgk-species-state}
\end{equation}
Integrating the zeroth, linear, and quadratic moments of the binary
neutral gas BGK model yields the Eulerian component of the model:
\begin{equation}
  \partial_tU_a
  +
  \partial_x
  \begin{pmatrix}
    n_au_a\\
    m_an_au_a^2+p_a\\
    u_a(E_a+p_a)+Q_a
  \end{pmatrix}
  =
  \begin{pmatrix}
    0\\ R_a\\ S_a
  \end{pmatrix},
  \qquad
  Q_a=\frac{m_a}{2}\int(v-u_a)^3f_a\,dv.
  \label{eq:bgk-moment-system}
\end{equation}
The self-collision BGK operator exactly conserves the first three kinetic
moments, and therefore does not contribute to the Eulerian subsystem. 
The cross collisions contribute sources in the linear and quadratic moments, but
satisfy $R_1 = - R_2$ and $S_1 = - S_2$. Hence, the total momentum and energy 
equations are locally conservative, even if the individual species can exchange
momentum and energy. Integrating the linear and quadratic moments of the kinetic BGK model, we find:
\begin{equation}
  R_1
  =
  \mu_{12}n_1n_2C_xK_{12}(u_2-u_1),
  \qquad
  R_2=-R_1,
  \label{eq:bgk-momentum-source}
\end{equation}
and, 
\begin{equation}
  S_1
  =
  n_1 n_2 C_x K_{12}
  \left[
    \frac12(\theta_\times-\theta_1)
    +\frac{m_1}{2}(u_\times^2-u_1^2)
  \right],
  \qquad
  S_1 = - S_2. 
  \label{eq:bgk-energy-source}
\end{equation}

\paragraph{Kinetic characteristics.} In Equation~\eqref{eq:binary-bgk}, we see that the 
conservative vector field is simply $\mathcal{V}_a = (V_a, 0)$. Hence, for a launch label
$\xi=(x_0,v_0)$, the physical characteristics $Z_a=(X_a,V_a)$ satisfy
\begin{equation}
  \dot X_a=V_a,
  \qquad
  \dot V_a=0,
  \label{eq:bgk-characteristics-physical}
\end{equation}
and the characteristic map is volume preserving. Therefore, making the change of 
coordinates $F_a(t;\xi) = f_a(t,Z_a(t;\xi))$ and following the procedure described in
Section~\ref{sec:continuum-ode-reduction}, we find that the Lagrangian density satisfies
\begin{equation}
  \dot{F}_a
  =
  B_a-\lambda_aF_a,
  \qquad\text{where}\quad
  \lambda_a\coloneqq\nu_{aa}+\nu_{ab},
  \quad
  B_a\coloneqq\nu_{aa}\mathcal M_a+\nu_{ab}\mathcal M_a^\times.
  \label{eq:bgk-lagrangian-relaxation}
\end{equation}
Equations~\eqref{eq:bgk-moment-system},
\eqref{eq:bgk-characteristics-physical}, and
\eqref{eq:bgk-lagrangian-relaxation} are the desired $(U,Z,F)$ realization.
The Eulerian system in Equation~\eqref{eq:bgk-moment-system} requires only 
the heat-flux, $Q_a$, as input from the kinetic state to be a closed system.
Moreover, $Q_a=0$ in local thermodynamic equilibrium (LTE), i.e. when the 
pointwise velocity distribution is Maxwellian.

\paragraph{A normalized micro--macro representation.} For reconstruction
and moment closure, we use a species-wise micro--macro decomposition
\cite{bennoune-lemou-mieussens-2008,jin-shi-2010,gamba-jin-liu-2019}
in which the kinetic residual is expressed relative to the local Maxwellian
and in centered, thermally scaled velocity coordinates. This representation
factors out the density, bulk velocity, and thermal scale, leaving a
dimensionless description of the departure from the species Maxwellian.
Define the thermal velocity, $v_{{\rm th},a}$, dimensionless peculiar velocity,
$w$, and standard Maxwellian weight, $\mu(w)$, by
\begin{equation}
  v_{{\rm th},a}=\sqrt{\frac{2\theta_a}{m_a}},
  \qquad
  w=\frac{v-u_a}{v_{{\rm th},a}},
  \qquad
  \mu(w)=\pi^{-1/2}e^{-w^2},
  \label{eq:bgk-normalized-coordinate}
\end{equation}
so that we may rewrite the kinetic distribution in the following form:
\begin{equation}
  f_a(t,x,u_a+v_{{\rm th},a}w)
  =
  \frac{n_a}{v_{{\rm th},a}}
  \mu(w)\,[1+h_a(t,x,w)].
  \label{eq:bgk-normalized-shape}
\end{equation}
The above formula defines $h_a$, the relative deviation of the phase-space
density from the species local Maxwellian. This perturbative representation
is convenient in near-LTE regimes. Since the local Maxwellian has the same
density, velocity, and temperature as $f_a$, we have
\begin{equation}
  \int (1,w,w^2)\,\mu(w)h_a\,dw=0,
  \qquad
  Q_a
  =
  \frac{m_an_av_{{\rm th},a}^3}{2}
  \int w^3\mu(w)h_a\,dw.
  \label{eq:bgk-residual-moments}
\end{equation}
Thus, when $h_a=0$, species $a$ is locally Maxwellian, and $h_a$ retains
precisely the nonequilibrium kinetic information needed to compute the heat flux.
In our numerical framework, we use $h_a$ as a normalized Eulerian representation 
for reconstruction and moment evaluation, while the semi-Lagrangian variables 
remain $(U,Z,F)$. 

\subsection{Limiting regimes} 
The binary neutral gas BGK model has three limiting asymptotic regimes. When
$C_s=C_x=0$, Equation~\eqref{eq:binary-bgk} reduces to collisionless free
streaming.  In the limit $C_s\to\infty$ with $C_x=0$, each species relaxes
independently to a local Maxwellian, giving two uncoupled one-dimensional
Euler gases with ratio of specific heats $\Gamma=3$.  
Finally, when $C_s,C_x\to\infty$, the species
approach a common velocity and temperature,
$u_1=u_2=u$ and $\theta_1=\theta_2=\theta$, with $Q_a\to0$. The mixture again
satisfies the $\Gamma=3$ Euler equations, but with
\begin{equation}
  \rho=m_1n_1+m_2n_2,
  \qquad
  p=(n_1+n_2)\theta,
  \qquad
  E=\frac12\rho u^2+\frac12p,
  \label{eq:bgk-equilibrium-mixture}
\end{equation}
while the species composition is advected with the common velocity.

\subsection{NPRK Partition}
To stably step over the collisional timescale, we keep the collisional exchange implicit. 
In the Euler subsystem we evaluate the transport flux, including the heat-flux closure, 
and collision coefficients explicitly at the completed stage value, while computing the 
collisional momentum and energy exchange at the current stage: i.e.,
\begin{equation}
\begin{split}
  \widehat R_1
  &=\mu_{12}\,\overline{\kappa}\,
   (\widehat u_2-\widehat u_1),
  \qquad
  \widehat R_2=-\widehat R_1,
  \\
  \widehat S_a
  &=\overline{\kappa}
   \left[
     \frac12(\widehat\theta_\times-\widehat\theta_a)
     +\frac{m_a}{2}
      (\widehat u_\times^2-\widehat u_a^2)
   \right],
  \qquad
  \widehat S_1+\widehat S_2=0,
\end{split}
  \label{eq:bgk-nprk-exchange}
\end{equation}
where
$\overline{\kappa}
=C_x\overline n_1\overline n_2
K_{12}(\overline\theta_1,\overline\theta_2)$,
is evaluated explicitly
while $\widehat u_\times$ and $\widehat\theta_\times$ are formed from the
current stage.  The free-streaming characteristic equation is taken entirely
from the implicit argument and its stages are solved analytically.  Finally, along each
characteristic we use
\begin{equation}
  \scrR_{F_a}(\widehat Y,\overline Y)
  =
  \overline\nu_{aa}
  \left(
    \mathcal M_a[\widehat U(\widehat X_a)](\widehat V_a)
    -\widehat F_a
  \right)
  +
  \overline\nu_{ab}
  \left(
    \mathcal M_a^\times[\widehat U(\widehat X_a)](\widehat V_a)
    -\widehat F_a
  \right),
  \label{eq:bgk-nprk-kinetic}
\end{equation}
with the barred collision frequencies evaluated explicitly entirely from the
previously completed stages.
This partition preserves the pairwise cancellation of the
collisional momentum and energy exchanges, and hence the corresponding
linear invariants of the Euler subsystem.

\section{Numerical results}\label{sec:results}

This section demonstrates our proposed framework across a variety of problems. We abbreviate IMEX--NPRK2[42]b and IMEX--NPRK3[54]-Sa as $2[42]b$ and $3[54]$-Sa, respectively. Parameters and discretization details are provided in \Cref{sec:results:disc}, followed by formal convergence studies in \Cref{sec:results:conv} on smooth nonstiff, smooth stiff, and shock profile problems. Adaptive time-stepping is demonstrated and analyzed in \Cref{sec:results:adaptive}, and the complete framework is demonstrated on more complex and realistic problems in \Cref{sec:results:physics}.

\subsection{Numerical discretization}\label{sec:results:disc}
The Eulerian moments $U_a$, kinetic state $\psi_a=n_ah_a$, and heat flux $Q_a$
are stored as point values on a uniform spatial grid
$x_i=x_0+(i+\tfrac12)\Delta x$. The moment equations use a conservative
finite-difference method with component-wise third-order WENO reconstruction
and species-wise local Lax--Friedrichs flux splitting
\cite{jiang1996weno, shu2020weno,toro2009}. Both methods use the same spatial discretization.

The kinetic state is represented on a uniform normalized-velocity grid
$w_q\in[-6,6]$ with odd $N_w$ and composite Simpson weights
$\varpi_q=\omega_q\mu(w_q)$. In the neutral-gas BGK model, the characteristic
stage equations are solved analytically. Departure values use fourth-order
WENO interpolation \cite{macdonald2008level} of the macroscopic frame in space and of
$\zeta_a=\log(1+h_a)$ in space and normalized velocity;
the logarithmic reconstruction ensures that the reconstructed factor $1+h_a$
is positive at the departure points.

Signed NPRK stage combinations can produce kinetic states that
violate positivity or the discrete moment constraints. To restore moment conservation while enforcing positivity, at the end of each time-step, we
reconstruct the kinetic output at $t_{n+1}$ and apply a relative-entropy
projection \cite{csiszar1975divergence} once per species and spatial node.
Let $\chi^{\rm prov}_{a,q}=1+h_{a,q}$ be the provisional factor multiplying
the local Maxwellian, and set
$\chi_{a,q}=\max\{\chi^{\rm prov}_{a,q},10^{-12}\}$. We define
\begin{multline}
  \widehat\chi_a=(\widehat\chi_{a,q})_q
  =\arg\min_{\{\varphi_q>0\}}
  \sum_q\varpi_q\left[
    \varphi_q\log\!\left(\frac{\varphi_q}{\chi_{a,q}}\right)
    -\varphi_q+\chi_{a,q}
  \right], \\
  \text{such that}\quad
  \sum_q\varpi_q(\varphi_q-1)
  \begin{pmatrix}1\\w_q\\w_q^2\end{pmatrix}=0,
  \label{eq:bgk-entropic-normalization}
\end{multline}
where $\varpi_q$ are the Gaussian-weighted Simpson weights. The minimizer is
positive by construction and enforces the discrete moment constraints; the
constraints are solved to a maximum absolute residual of $10^{-12}$. Applying
the projection only at the end of each time-step leaves the NPRK stage equations
unchanged. For greater robustness, one may enforce moment preservation at each stage. However this may result in order degradation in some scenarios, and we have not found projection within the stage equations necessary.
Related exponential representations have also been used to preserve
positivity in discretizations of the nonlinear Landau collision operator
\cite{hirvijoki2018energy}. For the projected output, writing
$\widehat h_{a,q}=\widehat\chi_{a,q}-1$, the heat-flux closure is
\begin{equation}
  Q_a=\frac{m_an_a v_{{\rm th},a}^3}{2}
      \sum_q\varpi_qw_q^3\widehat h_{a,q}.
  \label{eq:bgk-discrete-heat-flux}
\end{equation}

The Eulerian transport CFL number at time step $k$ is the maximum acoustic
wave speed over species and spatial nodes, multiplied by $\Delta t_k/\Delta x$:
\begin{equation}
  \mathrm{CFL}_{\rm E}^{k}
  =\frac{\Delta t_k}{\Delta x}
   \max_{a,i}\left(|u_{a,i}^{k}|
   +\sqrt{\frac{3p_{a,i}^{k}}{m_an_{a,i}^{k}}}\right).
  \label{eq:eulerian-transport-cfl}
\end{equation}
The sound speed is that of the $\Gamma=3$ Euler subsystem; a reported maximum
over a run also takes the maximum over its time steps. Appendix~\ref{app:eulerian-cfl}
derives the corresponding linearized limits $C_{\max}^{(3,2)}\approx0.8736$
and $C_{\max}^{(3,3)}\approx0.7625$ for the NPRK methods.

In several of the numerical studies below, it is convenient to report the 
time-step size relative to the collisional relaxation time. At time $t$, define
\begin{equation*}
  \nu_{\max}(t)=\max_{a,x}\left(\nu_{aa}(x,t)+\nu_{ab}(x,t)\right),
\end{equation*}
the maximum total collision frequency over species and space. For a simulation
on $[0,T]$, let $\nu_{\max,T}=\max_{0\leq t\leq T}\nu_{\max}(t)$. Thus,
$\nu_{\max}(t)\Delta t$ compares a time step with the shortest collisional
relaxation time at time $t$, while $\nu_{\max,T}\Delta t$ uses the maximum
collision frequency over the full simulation.

\paragraph{Default choices.}
Unless stated otherwise, simulations use the $2[42]b$ method with adaptive
H211b time-stepping; $3[54]$-Sa is included in method comparisons. We use the
common WENO3 spatial discretization, fourth-order WENO kinetic reconstruction,
$w\in[-6,6]$ with $N_w=257$ nodes and composite Simpson quadrature, and a
positivity floor of $10^{-12}$. Convergence errors are reported in relative
$L^2$ for smooth tests and relative $L^1$ for shock profiles. Adaptive error
estimates use $\mathrm{atol}=10^{-7}$ and $\mathrm{rtol}=10^{-4}$, and H211b
controls this scaled relative $L^1$ error with an acceptance threshold of
$0.9$. When setting a step by the Eulerian transport CFL condition, we use an
Eulerian transport CFL number of $0.5$, below both linearized limits in
Appendix~\ref{app:eulerian-cfl}.
This also sets the initial step of adaptive runs; thereafter H211b controls
the step without an Eulerian transport CFL ceiling. The $3(2)$ embedded output for $3[54]$-Sa uses the
error-quality minimizer $\vartheta_\star\approx0.10472222$ described in
Appendix~\ref{app:embedded-nprk3}.

\subsection{Convergence studies}\label{sec:results:conv}

The formal defect in Section~\ref{sec:formal-consistency} contains temporal,
spatial, and velocity-discretization contributions. We use a fourth-order WENO
reconstruction \cite{macdonald2008level} in normalized velocity and fix $N_w=257$; at this resolution,
the velocity-space error is negligible over the refinements reported.
For $2[42]b$ with WENO3 \cite{jiang1996weno, shu2020weno}, the third-order spatial discretization is higher
order than the second-order time integrator. Under joint refinement with
$\Delta x\propto\Delta t$, the temporal error is therefore asymptotically
leading for smooth solutions. For $3[54]$-Sa with WENO3, the temporal and spatial errors are both third
order. Appendix~\ref{app:eulerian-cfl} shows that standard spatial
discretizations of order four or higher do not have a positive
resolution-independent linearized Eulerian transport CFL limit with NPRK3. We therefore use
WENO3 and refine space and time together. The resulting smooth-solution rate
measures joint convergence in space and time; the formal prediction is third
order, but this study does not separate the temporal error from the spatial
error.

For Studies~1 and~2, we set $N_t=2.5N_x$, or $\Delta x=2.5\Delta t$, to place
the time step near the linearized Eulerian transport CFL limit. At this resolution,
the maximum Eulerian transport CFL numbers
achieved over the whole simulation in Studies~1 and~2
are $0.717$ and $0.751$, respectively, below the linearized Eulerian transport
CFL limits derived in Appendix~\ref{app:eulerian-cfl}.

\paragraph{Smooth non-stiff convergence.}
We use collisionless free streaming on the periodic domain $x\in[0,1]$:
\[
f_a(x,v,0)=\mathcal{M}_a(v)\bigl[1+0.1\cos(2\pi x)\bigr],
\qquad (m_1,m_2)=(1,2),
\qquad \theta_1=\theta_2=1,
\]
where $ C_s=C_x=0$ and $\mathcal{M}_a$ is the unit-density Maxwellian. Since $C_s=C_x=0$,
there is no collisional relaxation timescale, so this is a non-stiff
regime with timescales fully defined by each species transport. The exact solution is
\[
f_a(x,v,t)=\mathcal{M}_a(v)\bigl[1+0.1\cos(2\pi(x-vt))\bigr].
\]
We refine jointly with $N_x\in\{40,80,160,320,640\}$ and set
$N_t=\Delta t^{-1}=2.5N_x$. At final time $T=0.1$, each run takes $TN_t$
fixed steps.

This test provides a baseline for the convergence behavior predicted by the 
formal consistency analysis, without the collisional effects that can lead to 
stiff order reduction, as seen in the following study.
Table~\ref{tab:study1-joint} reports relative $L^2$ errors against the exact
solution for the conservative state $U$, kinetic distribution $f$, and heat
flux $Q$. The norm of $f$ is taken in physical phase space, with
$dv=v_{\rm th}\,dw$ on each species' local velocity grid. 
Here, we see that across all variables we get the expected second and third order 
accuracy of 2[42]b and 3[54]-Sa with joint refinement of $\Delta t$ and $\Delta x$.

\begin{table}[!htbp]
\centering
\input{figures/study_1/convergence_table.tex}
\caption{Joint-refinement relative $L^2$ errors for collisionless free streaming against the exact solution. Observed rates use successive levels with $\Delta x=2.5\Delta t$.}
\label{tab:study1-joint}
\end{table}

\paragraph{Smooth stiff joint convergence.} The goal of this test is to study how
convergence depends on resolving the collisional timescale. 
The collision frequencies are chosen so that the coarsest 
time-step size in the study is significantly larger than the collisional
time-scale. As the time-step is refined we transition into a regime that 
resolves the collisional timescale. 

We consider a periodic binary state on $x\in[0,1)$ with
$(m_1,m_2)=(1,2)$ and mean densities $(\bar n_1,\bar n_2)=(1,0.8)$:
\[
n_a(x,0)=\bar n_a[1+0.1\cos(2\pi x)],\quad
u_a(x,0)=0.1\sin(2\pi x),\quad
\theta_a(x,0)=1+0.1\cos(2\pi x).
\]
The initial distributions are local Maxwellians. We set $C_s=C_x=25$ and
evolve to $T=0.1$. 
Although the magnitude of the collisional timescale is largely set by the
constants $C_s$ and $C_x$, the total collision frequency is state dependent
and varies in space and over the simulation.
The coarsest run reaches $\nu_{\max,T}\Delta t=6.91$, placing it in the
un-resolved regime; refinement proceeds through $\nu_{\max,T}\Delta t<1$.
As in the previous convergence study, 
we jointly refine with $N_x\in\{20,40,80,160,320,640\}$ and set
$N_t=\Delta t^{-1}=2.5N_x$. Table~\ref{tab:study2-stiff} reports relative
$L^2$ errors in $U$, $f$, and $Q$ against same-method reference solutions
at $N_x=2560$.

\begin{table}[!htbp]
\centering
\input{figures/study_2/convergence_table.tex}
\caption{Joint-refinement relative $L^2$ errors against a reference computed with the same NPRK method at $N_x=2560$, $N_w=257$, with $\Delta x=2.5\Delta t$. Observed orders use successive refinement levels.}
\label{tab:study2-stiff}
\end{table}

Results are shown in Table \ref{tab:study2-stiff}. Here we see that 
$2[42]b$ obtains second order across all tested $\Delta t$. In contrast, $3[54]$-Sa exhibits order reduction at larger $\nu_{\max,T}\Delta t$, particularly in $p_Q$, with convergence improving and approaching formal 3rd-order as $\Delta t$ decreases.

\paragraph{Smooth stiff temporal convergence.}
We fix $N_x=160$ and $N_w=257$ and use $40$, $80$, $160$, $320$, and $640$
steps to $T=0.1$. The coarsest step satisfies the Eulerian transport CFL
condition on this grid. We set $C_s=C_x=60$ so that the refinement sequence
crosses from $\nu_{\max,T}\Delta t>1$ to $\nu_{\max,T}\Delta t<1$. Each method is
compared with its own same-grid reference, computed using eight and sixteen
times the finest test's step count for $2[42]b$ and $3[54]$-Sa, respectively.
Table~\ref{tab:study2-stiff-temporal}
reports the errors and observed rates. The $2[42]b$ rates remain close to
second order. The finest $3[54]$-Sa rates remain below the expected third order. 
Thus, the sub-third-order NPRK3 rates in the joint-refinement study persist 
under temporal refinement.
The reduced temporal rates observed here are qualitatively similar to previously
observed order reduction for high-order semi-Lagrangian BGK schemes near the fluid 
limit \cite{boscarino-cho-2022-order-reduction}.

\begin{table}[!htbp]
\centering
\input{figures/study_2/temporal_convergence_table.tex}
\caption{Fixed-grid temporal refinement for the smooth stiff problem at $N_x=160$ and $N_w=257$. Errors are relative $L^2$ differences against same-grid, same-method references. Observed orders use successive refinement levels.}
\label{tab:study2-stiff-temporal}
\end{table}

\paragraph{Shock profile joint convergence.}
In this test, we consider a periodic problem on $x\in[0,1)$ which begins 
from a smooth state and develops into a shock. We let
$(m_1,m_2)=(1,2)$, $(n_1,n_2)=(0.6,0.4)$,
$u_1(x,0)=u_2(x,0)=0.4\sin(2\pi x)$, and $\theta_1=\theta_2=1$.
The initial distributions are local Maxwellians. We set $C_s=C_x=2\times10^6$
and evolve to $T=0.6$. On each refinement grid we use the fixed step
$\Delta t=\Delta x/5$, which is adequate to keep the time-step below the
linear Eulerian transport CFL limit in this example. For each method, we compare against
its own $N_x=2048$ reference solution.
Table~\ref{tab:study3-smooth-to-shock} reports relative $L^1$ differences in
$U$ and $f$; rates use successive errors.
Both methods show approximately first-order convergence in $U$ and $f$, as
expected for shock profiles. At this collision strength the heat-flux signal
is negligible, so its relative error is not reported. Notice that the errors 
from both the 2[42]b and 3[54]-Sa methods are nearly identical in this test.
This is likely because the spatial WENO discretization reduces to first order at 
the shock front, causing spatial error to dominate temporal error. 

\begin{table}[!htbp]
\centering
\input{figures/study_3/convergence_table.tex}
\caption{Joint spatial and temporal refinement for the smooth-to-shock problem with fixed $\Delta t=\Delta x/5$. Errors are relative $L^1$ differences from a method-specific $N_x=2048$ reference; rates use successive errors.}
\label{tab:study3-smooth-to-shock}
\end{table}

\paragraph{Shock profile temporal convergence.}
We repeat the smooth-to-shock problem at fixed $N_x=256$ and $N_w=257$,
refining only the time step and comparing each method with its own same-grid
reference solution computed with eight times the step count of the finest
test. Table~\ref{tab:study3-smooth-to-shock-temporal} reports the
relative $L^1$ errors and observed rates. 
The temporal refinement gives rates close to second order for $2[42]b$ 
and third order for $3[54]$-Sa, in contrast to the sub-third-order NPRK3 
rates in the smooth-stiff test. This is consistent with previous results of NPRK applied to radiative-driven shocks, where higher than first order convergence in time for a fixed spatial mesh can be observed even in shock problems \cite{southworth2024implicit}. 

\begin{table}[!htbp]
\centering
\input{figures/study_3/temporal_convergence_table.tex}
\caption{Fixed-grid temporal refinement for the smooth-to-shock problem at $N_x=256$ and $N_w=257$. Errors are relative $L^1$ differences against same-grid, same-method references at $T=0.6$; rates use successive errors.}
\label{tab:study3-smooth-to-shock-temporal}
\end{table}

\subsection{Adaptive time-stepping}\label{sec:results:adaptive}

\paragraph{Error estimator efficacy.}
In this test, we assess the effectiveness 
of adaptive time-stepping in the smooth and shock regimes using the same three
tests used in Section~\ref{sec:results:conv}.
Starting from the final state of a representative run from each convergence
study, we estimate the effectivity and local order from one-step updates at
three successively halved time steps, holding the spatial and velocity grids
fixed. The smooth-stiff and shock starting states are taken from their
temporal-refinement studies. For each trial, a same-method reference is
computed by advancing the same state through 64 equal substeps over the trial
interval.
We let $U$ and $\widehat U$ be the principal and embedded updates, and let
$U_{\rm ref}$ be the substepped reference. The local effectivity is
defined by
\begin{equation}
\mathcal I_{\rm eff}
={\frac{\|U-\widehat U\|_{L^1}}
       {\|U_{\rm ref} - \widehat U\|_{L^1}}},
\label{eq:effectivity-study4}
\end{equation}
where the norms use the scaled relative $L^1$ measure described above.

Table~\ref{tab:study4-effectivity} reports effectivity and the observed orders
of the embedded and principal local error. The principal local error is
formally one order higher than the global order of the method. The observed orders largely follow results from the previous section, with $2[42]b$ observing the expected principle \emph{and} embedded order. Effectivity is close to one across all tests for $2[42]b$, indicating it is likely a robust choice for embedded error estimates. Importantly, the first-order spatiotemporal convergence expected and observed in the joint-refinement shock study does not imply a comparably poor 
local temporal error estimate. These findings support the use of the embedded error as a local indicator for time-step control, even when shocks are present and spatial error dominates. In contrast, $3[54]$-Sa observes order reduction in the principle and embedded methods on the smooth stiff case, consistent with the previous sections, and also sees some order reduction in the embedded method applied to the shock profile. For $3[54]$-Sa, the smooth non-stiff case yields effectivity close to one, but the smooth stiff case sees relatively poor effectivity, and the shock profile moderate. In both of these cases, the effectivity improves as $\Delta t$ decreases and we observe less order reduction. The contrast between the smooth-stiff and shock cases may be due to the stiff non-equilibrium kinetic structure of the smooth-stiff solution, 
which is largely absent in the highly collisional, near-equilibrium shock case, but could cause order reduction of the coupled integrator.

\begin{table}[!htbp]
\centering
\input{figures/study_4/effectivity_table.tex}
\caption{Single-snapshot local effectivity for the three convergence tests. Each trial is compared with a same-method substepped reference; observed orders use successive time-step refinements.}
\label{tab:study4-effectivity}
\end{table}

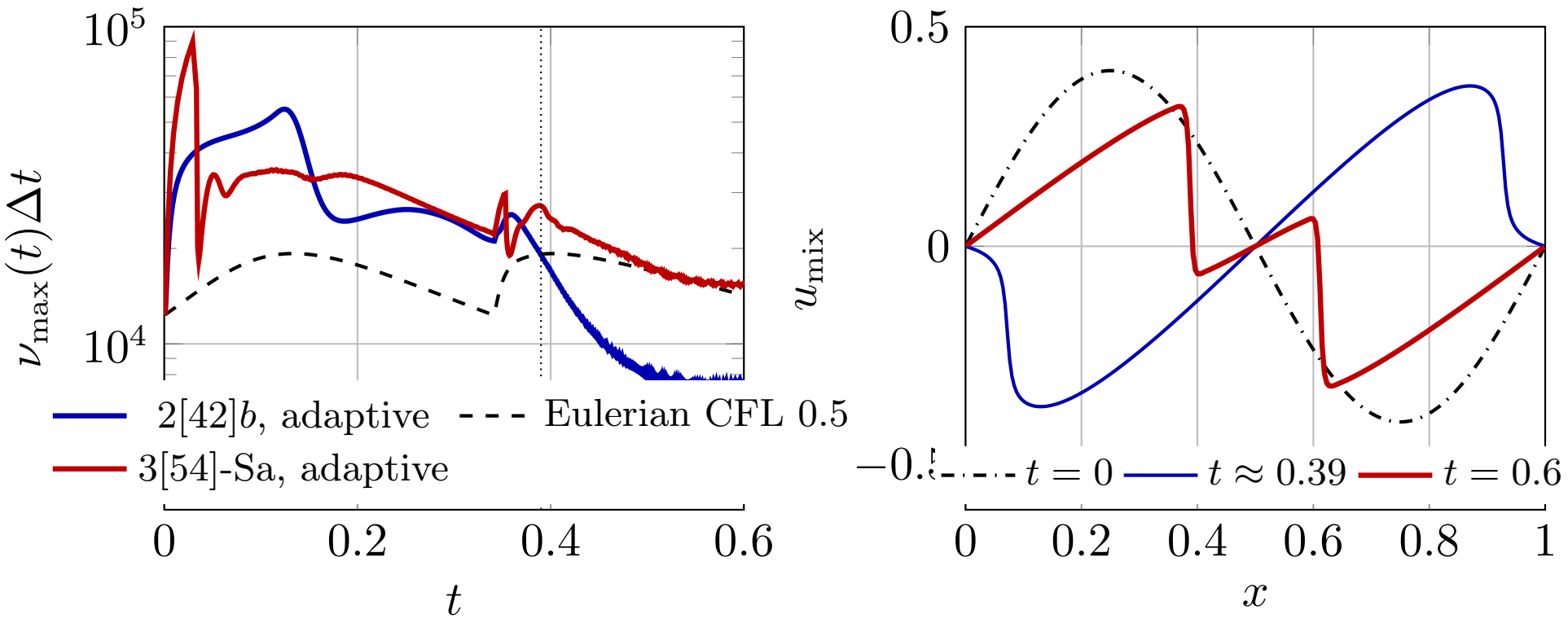
\begin{figure}[!htbp]
\centering
\input{figures/study_4/adaptivity.tex}
\caption{Adaptive time steps and mixture-velocity profiles for the smooth-to-
shock problem. 
Left: Time-steps as a function of time for both NPRK methods,
scaled by $\nu_{\max}(t)$; the Eulerian transport CFL $0.5$ curve is plotted for reference
and is computed from the $2[42]b$ solution, and the vertical dotted line marks 
approximate shock formation.
Right: mixture velocity at $t=0$, $t\approx0.39$, and $t=0.6$. The $2[42]b$
and $3[54]$-Sa profiles are visually indistinguishable.}
\label{fig:study4-adaptivity}
\end{figure}

\paragraph{Smooth-to-shock solution adaptivity.}
We apply adaptive stepping to the periodic smooth-to-shock problem previously considered
in the convergence studies with $N_x=256$, $C_s=C_x=2\times10^6$, and final time $T=0.6$.
Figure~\ref{fig:study4-adaptivity} shows time-steps taken by the adaptive $2[42]$b
and $3[54]$-Sa methods as a function of time. The figure also shows mixture-velocity 
profiles at $t=0$, near shock formation, and $t=0.6$. 

The adaptive steps remain much longer than the collisional relaxation time throughout, with
$\nu_{\max}(t) \Delta t \gg 1$. During the smooth phase prior to shock formation,
the time-steps remain above the plotted Eulerian transport CFL 0.5 reference. As the shock 
forms, near $t \approx 0.39$, both methods reduce their step sizes. The $2[42]$b time-step 
falls below the reference, while the $3[54]$-Sa time-step remains close to it. 
The reference CFL $0.5$ curve is a conservative linear-stability estimate for the Eulerian 
subsystem, not a step-size cap or an accuracy criterion. Since the controller selects steps 
using the embedded error estimate, crossing this reference implies neither instability
nor failure to meet the prescribed tolerance. Rather, it implies that the CFL reference is more 
restrictive than needed during the smooth phase, and that after shock formation, the $2[42]$b controller 
selects steps below the CFL reference to keep the estimated error below the prescribed tolerance. 

\subsection{Physical examples}\label{sec:results:physics}
We now consider physically motivated shock tube examples to demonstrate the
behavior of the full method with adaptive time-stepping in a realistic use
case. We use 2[42]b as the time-stepping method with adaptive time-stepping
in both examples.

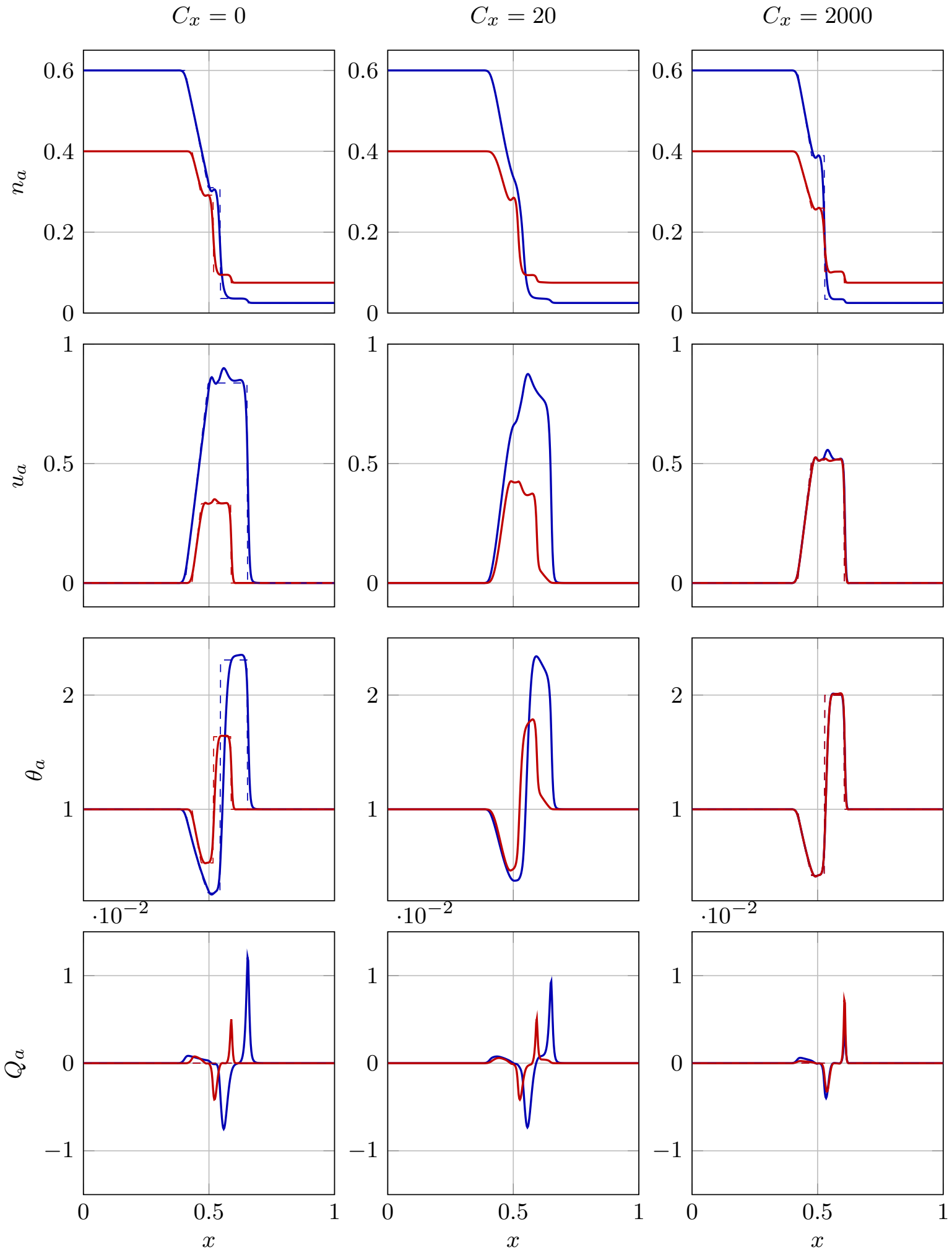
\begin{figure}[!htbp]
\centering
\resizebox{0.8\textwidth}{!}{%
\input{figures/study_5/riemann.tex}
}
\caption{Binary Riemann problem with varying cross-collision strength.
Columns show $C_x=0$, $20$, and $2000$; rows show density, velocity,
temperature, and heat flux. Blue and red denote species 1 and 2; solid curves
are computed profiles and dashed curves are Euler limits.}
\label{fig:study5-riemann}
\end{figure}

\paragraph{Collisional regimes exploration.}
To illustrate how interspecies collisions change the flow and the effectiveness
of our method in capturing the strongly-collisional limit, we consider an
outflow Riemann problem on $x\in[0,1]$, with the initial jump at $x=0.5$.
The left and right densities are
$(n_1,n_2)_L=(0.6,0.4)$ and $(n_1,n_2)_R=(0.025,0.075)$; both species start
with $u_a=0$ and $\theta_a=1$. With $C_s=2000$, we vary
$C_x\in\{0,20,2000\}$, use $N_x=400$, and evolve to $T=0.055$.
Figure~\ref{fig:study5-riemann} shows the density, velocity, temperature,
and heat-flux profiles for the three regimes. Dashed curves show the corresponding 
Euler limits in the first and third columns.
At $C_x=0$, the species follow independent fluid profiles; at $C_x=2000$,
their velocity and temperature profiles nearly coincide. The $C_x=20$ case
lies between these limits.

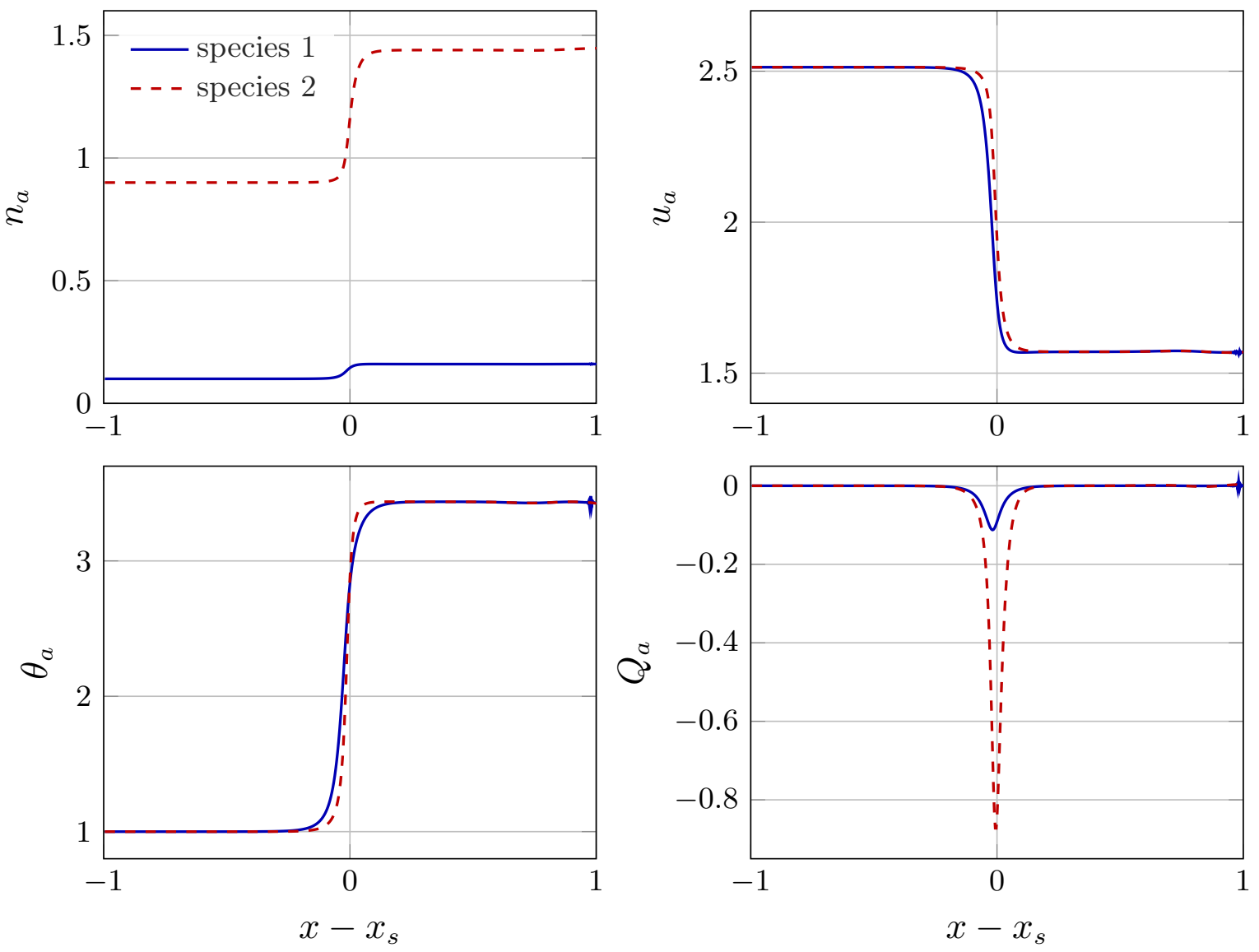
\begin{figure}[!htbp]
\centering
\resizebox{0.8\textwidth}{!}{
\input{figures/study_6/stationary_shock.tex}
}
\caption{Macroscopic profiles of the finite-collisionality normal shock at
$T=0.9$, centered at the density midpoint. Blue solid and red dashed curves
denote species 1 and 2, respectively.}
\label{fig:study6-shock}
\end{figure}

\begin{figure}[!htbp]
\centering
\includegraphics[width=0.8\textwidth]{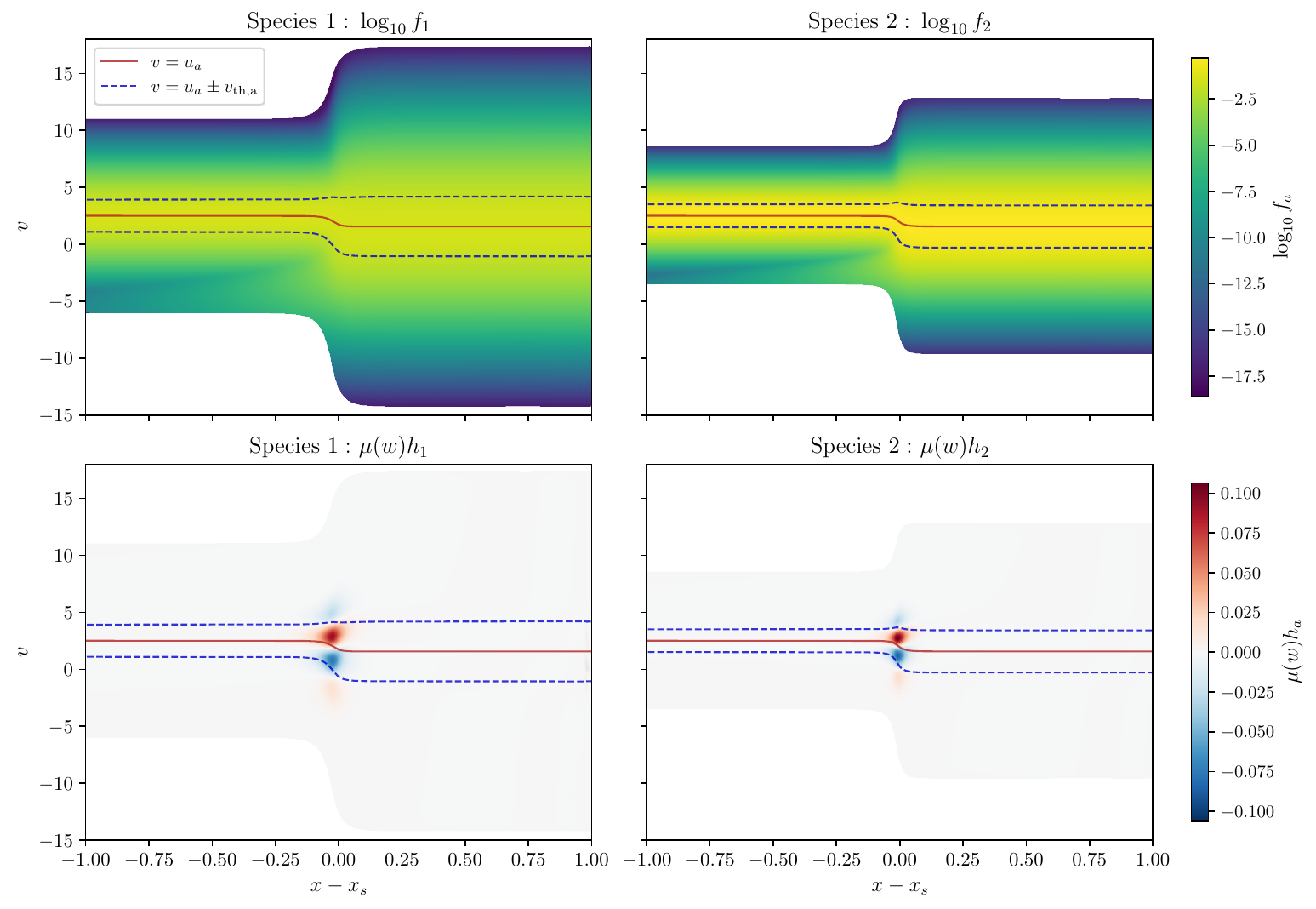}
\caption{Phase-space structure of the finite-collisionality shock at $T=0.9$.
Top: $\log_{10} f_a$; bottom: the kinetic correction $\mu(w)h_a$. Columns
show species 1 and 2. The solid firebrick curve marks $v=u_a$ and dashed
medium-blue curves mark $v=u_a\pm v_{{\rm th},a}$.}
\label{fig:study6-phase-space}
\end{figure}

\paragraph{Finite-collisionality kinetic structure.}
We finally examine a regime with relatively weak collisions, to exhibit the
nontrivial kinetic structure recovered by our method. We compute a binary normal
shock in its rest frame on $x\in[-1,1]$, with $(m_1,m_2)=(1,2)$ and upstream
and downstream Maxwellian reservoirs imposed as Dirichlet boundary data. The
upstream densities are $(n_1,n_2)=(0.1,0.9)$, with $\theta=1$ and common-fluid 
Mach number $2$; the downstream reservoir follows the $\Gamma=3$ 
Rankine--Hugoniot conditions.
We set $C_s=C_x=10$ and use $N_x=512$. A $\tanh$ transition of width
$0.08$ initializes the profile. We evolve to $T=0.9$.
Figures~\ref{fig:study6-shock} and
\ref{fig:study6-phase-space} show the macroscopic and phase-space structure.

\section{Conclusions}
\label{sec:conclusions}

This work introduces a unified temporal discretization framework for coupled kinetic and 
macroscopic models semi-discretized by semi-Lagrangian and Eulerian methods, respectively. 
We accomplish this by expressing the kinetic equation as a continuously indexed ODE along
its Lagrangian characteristics so that the full coupled system may be time-advanced using a single
NPRK method. The continuous ODE model is then closed at each stage by picking a finite set of quadrature
nodes to evaluate the kinetic moments which couple with the Eulerian subsystem. This unified discretization of the coupled Eulerian-semi-Lagrangian system
enables the immediate use of embedded error estimators and the associated adaptive time stepping frameworks widely studied in Runge--Kutta methods. Such adaptive algorithms are typically not available for operator splitting approaches, which either induce first-order operator-splitting errors that do not facilitate order-based error estimates or do not provide cheap embedded estimates. In this context, we also derive a stable embedding for the 3rd-order NPRK method to enable high-order adaptive time stepping.

We then use this coupled integration framework to study the binary neutral-gas BGK model. Numerical results demonstrate the expected convergence in the tested smooth regimes, while the NPRK3[54]-Sa method exhibits order reduction in the stiff strongly collisional limit. Both 2nd and 3rd order schemes obtain approximately first-order joint spatio-temporal convergence for shock profiles, but obtain higher order convergence in time when the spatial grid is fixed. As a result, the embedded estimator supports effective adaptive stepping in both smooth and shocked flow, demonstrating remarkable efficacy even in problems with shocks that exhibit spatio-temporal order reduction. Finally, the framework is demonstrated on more challenging physical problems, and shown to recover the expected limits as cross-collision strength varies.  Future work will apply the framework to additional coupled macroscopic–kinetic models, including
fluid electron, kinetic ion plasma models \cite{STANIER2019597,li-holderied-possanner-sonnendrucker-2024}
and radiation hydrodynamics \cite{Lowrie_1999};
more complex nonlocal collision operators such as the velocity-space diffusion Lenard-Bernstein model \cite{lenard1958plasma}
and Landau collision operators \cite{landau1936kinetic}; and explore the use of adaptive quadrature in velocity space.
For higher-dimensional extensions, we further plan to incorporate low-rank or tensor
representations of the kinetic state, as recently done in an adaptive-rank
Runge--Kutta semi-Lagrangian method \cite{sands-qiu-hayes-zheng-2026}.

\section*{Acknowledgments}
WB, BSS, and AD were supported by the Laboratory Directed Research and Development (LDRD) 
program of Los Alamos National Laboratory, project number 20260060DR. 
WB was additionally supported by the Director's Fellowship at Los Alamos National Laboratory, 
project number 20251151PRD1. Los Alamos National Laboratory Report LA-UR-26-30383. 

\section*{Data and Code availability statement}
The data and code use in this study are available from the corresponding author upon reasonable request.

\section*{Declarations}
The authors declare no competing interests.

OpenAI's ChatGPT and Anthropic's Claude were used in the preparation of this manuscript. 
The authors assume responsibility for all content.

\appendix
\section{The same-stage \texorpdfstring{$3(2)$}{3(2)} NPRK embedding}
\label{app:embedded-nprk3}

This appendix derives the embedded output~\eqref{eq:nprk354-embedded} of
IMEX--NPRK3[54]-Sa.  The second-order outputs that reuse the stages
of~\eqref{eq:nprk354sa} form a one-parameter family.  We restrict the
parameter to the interval on which the implicit underlying method of the
embedded output is A-stable, evaluate two metrics over that interval, and
choose the parameter from a plot of one metric against the other.

\paragraph{Embedded family.}
Write the stages of~\eqref{eq:nprk354sa} and its output as
\begin{equation*}
  Y_i=Y^n+\Delta t\sum_{j=2}^{i}a_{ij}\scrR(Y_j,Y_{j-1}),\qquad
  Y^{n+1}=Y^n+\Delta t\sum_{j=2}^{5}b_j\scrR(Y_j,Y_{j-1}),\qquad b_j=a_{5j}.
\end{equation*}
A same-stage output replaces $b$ by $\widehat b$.  The
first- and second-order conditions~\cite{buvoli-southworth-nprk} have the
solution set
\begin{equation}
  \widehat b(\vartheta)=
  \left(\tfrac12-\tfrac32\vartheta,\ \tfrac12-\tfrac12\vartheta,\
        \vartheta,\ \vartheta\right),
  \qquad \vartheta\in\RR .
  \label{eq:app-family}
\end{equation}
The principal weights are $b=\widehat b(2/3)$, so
$Y^{n+1}-\widehat Y^{n+1}$ is proportional to $\tfrac23-\vartheta$.  The
weights are nonnegative for $\vartheta\in[0,\tfrac13]$.

\paragraph{A-stable interval.}
Setting $\scrR(u,v)=G(u)$ reduces the scheme to its implicit underlying
DIRK method~\cite{buvoli-southworth-nprk}.  With the embedded weights, its
stability function is
\begin{equation*}
  \widehat R^{\{1\}}(z;\vartheta)
  =\frac{(9\vartheta-6)z^4+13z^3+22z^2-66z+36}{2(z-2)(z-1)(2z-3)^2}.
\end{equation*}
Its poles lie in the right half-plane, and
$|\widehat R^{\{1\}}(iy;\vartheta)|\le1$ for all real $y$ if and only if
$\vartheta\in\Theta_A:=[-\tfrac29,\tfrac7{18}]$.  We consider only
$\vartheta\in\Theta_A$, as in~\cite{southworth-walton-roberts-park-2025}.

\paragraph{Metric 1: error quality.}
We use the embedding-quality measures of Kennedy and
Carpenter~\cite{kennedy-carpenter-2003}, in the NPRK form
of~\cite[Sec.~3.2]{southworth-walton-roberts-park-2025}.  Let
$\tau^{(q)}$ and $\widehat\tau^{(q)}$ collect the order-$q$ truncation-error
coefficients of the principal and embedded outputs, i.e.\ the residuals of the
order-$q$ conditions~\cite{tran-southworth-buvoli-order}.  With
$\widehat p=2$,
\begin{equation*}
  B=\frac{\|\widehat\tau^{(4)}\|_2}{\|\widehat\tau^{(3)}\|_2},\qquad
  C=\frac{\|\widehat\tau^{(4)}-\tau^{(4)}\|_2}{\|\widehat\tau^{(3)}\|_2},\qquad
  E=\frac{\|\tau^{(4)}\|_2}{\|\widehat\tau^{(3)}\|_2}.
\end{equation*}
$B$ and $C$ measure how strongly the next-order terms contaminate the leading
term of the error estimate, and $E$ compares the leading error of the
principal output with the error estimate.  The same measures are computed for
the implicit~$\{1\}$ and explicit~$\{2\}$ underlying methods.  Each measure is
ideally one, and we define
\begin{equation}
  \mathcal J_{\rm err}(\vartheta)=
  \bigl\|\bigl(B,C,E,\,B_{\{1\}},C_{\{1\}},E_{\{1\}},\,
  B_{\{2\}},C_{\{2\}},E_{\{2\}}\bigr)-\mathbf 1\bigr\|_2 .
  \label{eq:app-Jerr}
\end{equation}

\paragraph{Metric 2: coupled-stiff stability.}
For $\scrR(u,v)=\lambda_1u+\lambda_2v$, let $\widehat R(z_1,z_2;\vartheta)$ be
the stability function of the embedded output, with
$z_r=\Delta t\lambda_r$.  Following~\cite[Sec.~4.5.2]{buvoli-southworth-nprk},
set $z_2=\epsilon z_1$ and let $|z_1|\to\infty$:
\begin{equation*}
  \widehat\beta_\infty(\epsilon;\vartheta)
  =\lim_{|z_1|\to\infty}\widehat R(z_1,\epsilon z_1;\vartheta)
  =\tfrac18\left[12\vartheta\epsilon^4+(6-9\vartheta)\epsilon^2
   +(12\vartheta-8)\epsilon+(9\vartheta-6)\right].
\end{equation*}
The output is stable in this limit if $|\widehat\beta_\infty|\le1$ for
$|\epsilon|\le1$.  We measure the violation by
\begin{equation}
  \delta_{\rm stab}(\vartheta)
  =\max_{|\epsilon|=1}|\widehat\beta_\infty(\epsilon;\vartheta)|-1 .
  \label{eq:app-dstab}
\end{equation}
The principal method has $\beta_\infty=\epsilon^4$ and
$\delta_{\rm stab}(2/3)=0$.  The embedded outputs in $\Theta_A$ all have
$\delta_{\rm stab}>0$.  This affects only the error estimate, since the
solution is always advanced by the principal output.

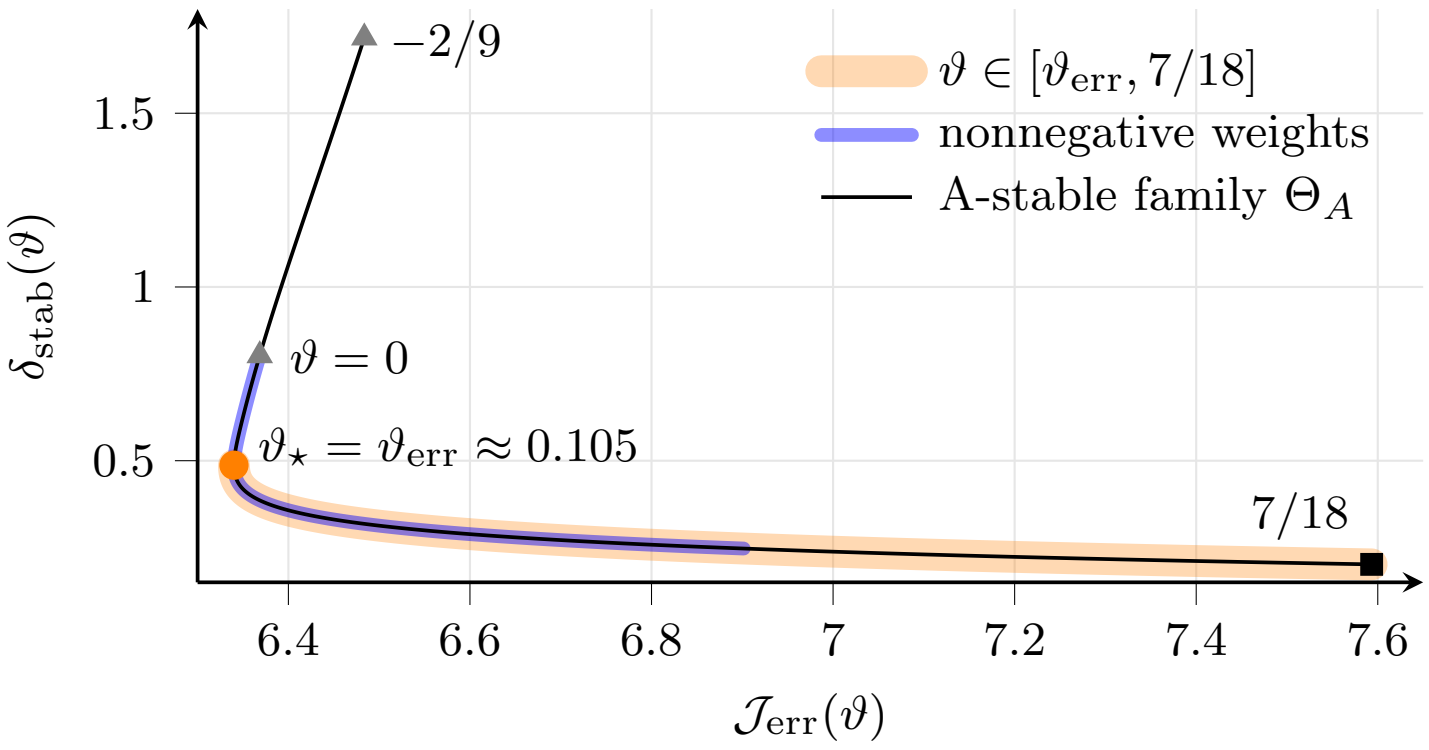
\begin{figure}[!htb]
  \centering
  \input{figures/appendix/nprk354_embedded_pareto}
  \caption{Error-quality metric~\eqref{eq:app-Jerr} against coupled-stiff
  stability metric~\eqref{eq:app-dstab} for $\vartheta\in\Theta_A$.  The
  orange band marks $[\vartheta_{\rm err},7/18]$; the blue band marks the
  outputs with nonnegative weights, $\vartheta\in[0,1/3]$.}
  \label{fig:embedded-pareto}
\end{figure}

\paragraph{Choice of \texorpdfstring{$\vartheta$}{theta}.}
Figure~\ref{fig:embedded-pareto} plots $\mathcal J_{\rm err}$ against
$\delta_{\rm stab}$ over $\Theta_A$.  $\mathcal J_{\rm err}$ is minimized at
$\vartheta_{\rm err}\approx0.105$, and $\delta_{\rm stab}$ decreases
monotonically in $\vartheta$.  We select the error-quality minimizer,
$\vartheta_\star=\vartheta_{\rm err}\approx0.10472222$, which gives
$\widehat b\approx(0.34291667,0.44763889,0.10472222,0.10472222)$,
i.e.~\eqref{eq:nprk354-embedded}.

\section{Derivation of the one-step consistency defect}
\label{app:formal-error}

Let $Y^n=Y(t_n)$, and let $\Phi_{\Delta t}$ denote the exact continuum
flow.  In the following, continuum states compared with discrete states 
are evaluated at the spatial and phase-space grid points; 
all norms below are maxima over these values.  
Write $\mathcal D_x$ and $\mathcal D_{x,h}$ for the continuum and
discrete Eulerian spatial operators.  Let $h_x$ and $p_x$ be the Eulerian
mesh spacing and spatial order. Let $\mathcal M$ and $\mathcal M_h$ denote
the exact kinetic moment functional and its quadrature approximation, with spacing
$h_\eta$ and order $q_\eta$.  The operator $\mathcal I_h$ reconstructs
kinetic values from the grid points, with spacing $h_\eta$ and order $r_\eta$.

To separate each source of discretization error in a telescoping sum, let
$\Phi_{\Delta t}^{x,h}$ be the exact-in-time flow after replacing only the
Eulerian spatial operator by $\mathcal D_{x,h}$.  
Let $\mathcal N_{\Delta t}^{x,h}$ be the order-$p$
NPRK step applied to that same spatially semidiscrete system.  
Let $\mathcal N_{\Delta t,h}^{\mathrm{pt},\mathcal M_h}$
use the discrete Eulerian operator and moment quadrature, but exact initial
kinetic values at the off-grid departure and remap points generated by the
NPRK characteristics.  
Finally, we denote fully-discrete time-step 
$\mathcal N_{\Delta t,h} = \mathcal N_{\Delta t,h}^{\mathcal I_h,\mathcal M_h}$, 
which uses $\mathcal I_h$ to reconstruct the off-grid values.  

Using the above definitions, we define the successive approximations to the full 
time-step as follows:
\begin{multline}
  A_0=\Phi_{\Delta t}(Y^n)=y(t_{n+1}),\quad
  A_1=\Phi_{\Delta t}^{x,h}(Y^n),\quad
  A_2=\mathcal N_{\Delta t}^{x,h}(Y^n),\\
  A_3=\mathcal N_{\Delta t,h}^{\mathrm{pt},\mathcal M_h}(Y^n),\quad
  A_4=\mathcal N_{\Delta t,h}^{\mathcal I_h,\mathcal M_h}(Y^n).
\end{multline}
Thus, the one-step consistency defect is $\tau_h^{n+1}=A_4-A_0$, and adding one approximation at a time gives
\begin{equation*}
  \tau_h^{n+1}
  =\underbrace{(A_1-A_0)}_{\text{Eulerian spatial}}
   +\underbrace{(A_2-A_1)}_{\text{NPRK time}}
   +\underbrace{(A_3-A_2)}_{\text{moment quadrature}}
   +\underbrace{(A_4-A_3)}_{\text{kinetic reconstruction}}.
\end{equation*}
Assuming smooth exact fields and characteristics, well-posed stage equations,
and the boundedness needed for the consistency and order estimates, we find
\begin{equation}
\begin{split}
  \|A_1-A_0\|_{\infty,h} &\lesssim \Delta t\,h_x^{p_x},\quad
  \|A_2-A_1\|_{\infty,h}\lesssim \Delta t^{p+1},\\
  \|A_3-A_2\|_{\infty,h} &\lesssim \Delta t\,h_\eta^{q_\eta},\quad
  \|A_4-A_3\|_{\infty,h}\lesssim \rho_{I,h},
\end{split}
\end{equation}
where $\rho_{I,h}$ is the maximum kinetic reconstruction error at the
departure and remap points.

To estimate $\rho_{I,h}$, let $s_j$ be the nearest
stored node to a departure point $s_j+\delta_\ell$.  Since $\mathcal I_h$
is interpolatory, and approximates derivatives with error $O(h_\ell^{r_\ell-1})$ for
smooth data,
\[
  \mathcal I_hg(s_j+\delta_\ell)-g(s_j+\delta_\ell)
  =\int_{s_j}^{s_j+\delta_\ell}
       \bigl[(\mathcal I_hg)'(s)-g'(s)\bigr]\,ds
  =O\!\left(|\delta_\ell|h_\ell^{r_\ell-1}\right).
\]
On a uniform grid, $|\delta_\ell|\le h_\ell/2$. This error is also bounded by
the displacement from the stored reference node.  For $\ell \in \{x,\eta\}$ and
$\dot Z_\ell=\mathcal V_\ell$, each NPRK stage and the output displace a
stored reference node by $\Delta t$ times a fixed linear combination of
characteristic velocities.  Define
\[
  C_{\rm N}:=\max\!\left\{\max_i\sum_{j,k}|a_{ijk}|,
                         \sum_{i,j}|b_{ij}|\right\},
  \qquad
  V_{\ell,\max}:=\sup|\mathcal V_\ell|,
\]
where the supremum is over the exact solution and its NPRK stage states.
Consequently,
\begin{equation}
  \rho_{I,h}\lesssim
  \sum_{\ell \in \{x,\eta\}} h_\ell^{r_\ell-1}
    \min\!\bigl(C_{\rm N}V_{\ell,\max}\Delta t,h_\ell\bigr),
  \label{eq:app-reconstruction-defect}
\end{equation}
where the sum is over reconstructed coordinates.  If
$\Delta t\le\min_{\ell}
 h_\ell/(C_{\rm N}V_{\ell,\max})$, this is
$O\!\left(\Delta t\sum_\ell V_{\ell,\max}h_\ell^{r_\ell-1}\right)$,
with the fixed NPRK coefficients absorbed into the constant.

Combining the four contributions gives
\[
  \|\tau_h^{n+1}\|_{\infty,h}
  \lesssim \Delta t^{p+1}
  +\Delta t\,h_x^{p_x}
  +\Delta t\,h_\eta^{q_\eta}
  +\rho_{I,h},
\]
as stated in~\eqref{eq:one-step-defect-bound}.

\section{Linearized Eulerian transport CFL limits}
\label{app:eulerian-cfl}

For the scalar test equation $y'=\sigma y$, set $z=\sigma\Delta t$ and
normalize $y^n=1$.  Let $K_i$ denote normalized explicit-stage amplitudes
entering the principal output actions.  For $2[42]b$,
\begin{equation*}
  K_1=1,\qquad K_2=1+\alpha zK_1,\qquad
  R_2(z)=1+z(\omega_1K_1+\omega_2K_2),
\end{equation*}
where $\alpha=(26+3\sqrt{2})/42$,
$\omega_1+\omega_2=1$, and $\omega_2\alpha=1/2$.  Thus
\begin{equation}
  R_2(z)=1+z+\tfrac12z^2.
  \label{eq:app-r2-euler}
\end{equation}
For $3[54]$--Sa, the stage amplitudes and principal output satisfy %
\begin{align*}
  K_1&=1, \\
  K_2&=1+zK_1,\\
  K_3&=1+z\left(-\tfrac23K_1+\tfrac23K_2\right),\\
  K_4&=1+z\left(\tfrac5{12}K_1-\tfrac5{12}K_2+\tfrac12K_3\right),\\
  R_3(z)&=1+z\left(-\tfrac12K_1+\tfrac16K_2+
                       \tfrac23K_3+\tfrac23K_4\right),
\end{align*}
which gives
\begin{equation}
  R_3(z)=1+z+\tfrac12z^2+\tfrac16z^3+\tfrac29z^4.
  \label{eq:app-r3-euler}
\end{equation}
The corresponding stability regions are $\{z\in\mathbb C:|R_j(z)|\le1\}$.

For the one-dimensional compressible Euler system, with the species
index suppressed, let $\rho$, $u$, and $p$ denote mass density, velocity, and
pressure. At a uniform state, the Euler flux
Jacobian has characteristic speeds $\lambda\in\{u-c,u,u+c\}$, where
$c=\sqrt{\Gamma p/\rho}=\sqrt{3p/\rho}$ for the $\Gamma=3$ case considered
in this work. Thus $a_{\rm L}=|u|+c$ bounds the magnitudes of these speeds.
Setting $C=a_{\rm L}\Delta t/\Delta x$, the normalized characteristic speed
$s=\lambda/a_{\rm L}$ lies in $[-1,1]$.
Linearizing the standard third-order WENO--LLF discretization about a uniform
state gives the Fourier symbol~\cite{lunet2017weno,shu2020weno,toro2009}
\begin{equation}
  \mu_s^{(3)}(\theta)=-\frac{1-e^{-i\theta}}{12}
  \left[-(1+s)e^{-i\theta}+(3+7s)+(7s-3)e^{i\theta}
  +(1-s)e^{2i\theta}\right],
  \label{eq:app-weno3-symbol}
\end{equation}
for $z=C\mu_s^{(3)}(\theta)$.
The linearized Eulerian transport CFL limit is the largest interval from zero that remains in
the stability region for every Fourier mode and characteristic speed:
\begin{equation*}
  C_{\max}^{(r,j)}=\sup\left\{C\ge0:
  |R_j(t\mu_s^{(r)}(\theta))|\le1\ \text{for all }t\in[0,C],\
  \theta\in[0,\pi],\ s\in[-1,1]\right\}.
\end{equation*}
Here $r$ is the WENO order and $j$ is the NPRK order. Numerical evaluation
gives $C_{\max}^{(3,2)}\approx0.8736$ and
$C_{\max}^{(3,3)}\approx0.7625$. 

\paragraph{Incompatibility of NPRK3 with higher-order stencils.} 
For a consistent, translation-invariant, real-coefficient discretization of
a first derivative with spatial order $p\ge4$, the smooth-state symbol
satisfies $\mu(\theta)=-i\theta+O(\theta^{p+1})$. Its real part is even in
$\theta$, so $\operatorname{Re}\mu(\theta)=O(\theta^6)$ or smaller. But
$|R_3(iy)|^2=1+\frac{13}{36}y^4+O(y^6)$; hence, for the right-going
characteristic and any fixed $C>0$, there exists $\theta > 0$ such that NPRK3 is unstable:
\[
  |R_3(C\mu(\theta))|^2
  =1+\frac{13}{36}C^4\theta^4+O(\theta^6)>1
\]
As a result, no positive resolution-independent Eulerian transport CFL limit exists.

\bibliography{references}

\end{document}

%% file: figures/overall_algorithm.tex
\begin{tikzpicture}[
  x=1cm,
  y=1cm,
  >=stealth,
  font=\footnotesize,
  flow/.style={->, thick, blue!65!black},
  history/.style={draw=black!55, fill=gray!8, rounded corners=2pt,
    align=center, inner sep=4pt, minimum height=1.05cm},
  stage/.style={draw=blue!65!black, very thick, fill=blue!4,
    rounded corners=2pt, align=center, inner sep=4pt, minimum height=1.05cm},
  output/.style={draw=black!55, fill=gray!8, rounded corners=2pt,
    align=center, inner sep=4pt, minimum height=1.05cm}
]

\node[history, text width=2.1cm] (input) at (1.35,0.10) {
  \textbf{Step data}\\[-1pt]
  $(U^n,g_h^n)$\\[-1pt]
  {\scriptsize $Z(t_n;\xi)=\xi$ \eqref{eq:init-cond}}
};

\draw[draw=blue!45!black, fill=blue!2, rounded corners=3pt]
  (2.65,1.28) rectangle (13.25,-1.30);
\node[font=\footnotesize\bfseries, text=blue!55!black, fill=white,
  inner sep=1.5pt] at (7.95,1.26) {Sequential NPRK stages $i=2,\ldots,s$};

\node[history, text width=2.45cm] (known) at (4.15,0.10) {
  \textbf{Known stage history}\\[-1pt]
  $\{(U_k,M_k)\}_{k=1}^{i-1}$\\[-1pt]
  {\scriptsize \eqref{eq:nprk-dimex}}
};
\node[stage, text width=3.25cm] (solve) at (7.69,0.10) {
  \textbf{Stage-$i$ solve}\\[-1pt]
  $U_i\;\longrightarrow\;Z_i\;\longrightarrow\;F_i$\\[-1pt]
  {\scriptsize \eqref{eq:U-stage-eq}--\eqref{eq:F-stage-system}}
};
\node[history, text width=3.0cm] (closure) at (11.50,0.10) {
  \textbf{Moment reduction}\\[-1pt]
  $\{f_i(z_q)\}_{q=1}^{N_q}\mapsto M_i$\\[-1pt]
  {\scriptsize \eqref{eq:stage-closure}}
};

\draw[flow] (input.east) -- (known.west);
\draw[flow] (known.east) -- (solve.west);
\draw[flow] (solve.east) -- (closure.west);

\draw[flow] (closure.south) -- (11.50,-1.02) -- (4.15,-1.02) -- (known.south);
\node[fill=white, inner sep=1pt, font=\scriptsize] at (7.95,-1.02)
  {append $(U_i,M_i)$ when $i<s$};

\node[output, text width=3.0cm] (terminal) at (14.95,0.10) {
  \textbf{Terminal update}\\[-1pt]
  \textbf{+ remap}\\[-1pt]
  {\scriptsize $(U^{n+1},g_h^{n+1},M^{n+1})$}\\[-1pt]
  {\scriptsize \eqref{eq:terminal-U}--\eqref{eq:terminal-closure}}
};
\draw[flow] (closure.east) -- (terminal.west);

\draw[draw=gray!65, fill=gray!2, rounded corners=2pt]
  (0.20,-1.65) rectangle (16.30,-5.65);
\node[font=\footnotesize\bfseries, anchor=west] at (0.48,-1.88)
  {Single quadrature-node calculation};
\draw[gray!45] (8.0,-2.02) -- (8.0,-5.42);

\node[anchor=north west, align=left, text width=7.0cm,
  font=\footnotesize] at (0.48,-2.15) {
  For each arrival pair $(z_q,\omega_q)$ from
  \eqref{eq:stage-quadrature}:\\[-1pt]
  \begin{enumerate}[label=\arabic*.,leftmargin=1.45em,itemsep=8pt,
    topsep=2pt,parsep=0pt]
    \item \textbf{$Z_i$-stage solve:} find $\xi_{i,q}$ with
      $Z_i(\xi_{i,q})=z_q$ \eqref{eq:stage-backtrace-residual}.
    \item \textbf{Reconstruct:} evaluate
      $F^n(\xi_{i,q})=\mathcal I_h[g_h^n](\xi_{i,q})$
      \eqref{eq:departure-reconstruction}.
    \item \textbf{$F_i$-stage solve:} solve for $F_i(\xi_{i,q})$
      using \eqref{eq:F-stage-eq}; return
      $f_i(z_q)=F_i(\xi_{i,q})$ to the moment reduction
      \eqref{eq:stage-closure}.
  \end{enumerate}
};

\node[font=\footnotesize\bfseries] at (11.75,-1.88)
  {Quadrature-node NPRK kinetic stage solve};
\draw[->, thick] (8.25,-5.15) -- (15.85,-5.15) node[below right] {$t$};
\draw[->, thick] (8.25,-5.15) -- (8.25,-2.30) node[above] {$z$};

\draw[gray!65, thick] (9.15,-4.90) -- (9.15,-2.55);
\draw[gray!65, thick] (14.95,-4.90) -- (14.95,-2.55);
\node[above] at (9.15,-2.55) {$t_n$};
\node[above] at (14.95,-2.55) {Stage $i$};
\foreach \y in {-2.58,-2.98,-3.38,-3.78,-4.18,-4.58} {
  \fill[gray!60] (9.15,\y) circle (1.5pt);
  \fill[gray!60] (14.95,\y) circle (1.5pt);
}

\draw[gray!55, thick]
  (9.15,-3.58) .. controls (10.45,-2.58) and (13.00,-4.18) .. (14.95,-2.98);
\draw[->, very thick, blue!70!black, shorten <=4pt, shorten >=4pt]
  (14.95,-2.88) .. controls (13.00,-4.08) and (10.45,-2.48) .. (9.15,-3.48);
\draw[->, very thick, orange!85!black, shorten <=4pt, shorten >=4pt]
  (9.15,-3.68) .. controls (10.45,-2.68) and (13.00,-4.28) .. (14.95,-3.08);

\fill[red!75!black] (9.15,-3.58) circle (2.3pt);
\fill[blue!70!black] (14.95,-2.98) circle (2.3pt);
\node[anchor=east] at (9.03,-3.58) {$\xi_{i,q}$};
\node[anchor=west] at (15.08,-2.98) {$z_q$};
\node[fill=white, inner sep=1pt, text=blue!70!black] at (13.40,-2.66)
  {$Z_i$-stage solve};
\node[fill=white, inner sep=1pt, text=orange!85!black] at (11.35,-3.88)
  {$F_i$-stage solve};

\node[anchor=south west, align=center, fill=white, draw=gray!55,
  rounded corners=1pt, inner sep=2pt, font=\scriptsize] (interp)
  at (9.47,-4.88) {$F^n(\xi_{i,q})=\mathcal I_h[g_h^n](\xi_{i,q})$};
\draw[->, thin, gray!70] (9.23,-3.68) -- (interp.north west);

\end{tikzpicture}

%% file: figures/study_1/convergence_table.tex
\small
\begin{tabular}{@{}llrrrrrr@{}}
\toprule
method & $\Delta t$ & $E_U$ & $p_U$ & $E_f$ & $p_f$ & $E_Q$ & $p_Q$ \\
\midrule
$2[42]b$ & $1.00\times 10^{-2}$ & $6.04\times 10^{-5}$ & -- & $5.68\times 10^{-5}$ & -- & $1.28\times 10^{-3}$ & -- \\
 & $5.00\times 10^{-3}$ & $1.37\times 10^{-5}$ & 2.14 & $1.17\times 10^{-5}$ & 2.28 & $1.72\times 10^{-4}$ & 2.90 \\
 & $2.50\times 10^{-3}$ & $3.30\times 10^{-6}$ & 2.06 & $2.66\times 10^{-6}$ & 2.14 & $2.69\times 10^{-5}$ & 2.68 \\
 & $1.25\times 10^{-3}$ & $8.10\times 10^{-7}$ & 2.02 & $6.38\times 10^{-7}$ & 2.06 & $5.98\times 10^{-6}$ & 2.17 \\
 & $6.25\times 10^{-4}$ & $2.01\times 10^{-7}$ & 2.01 & $1.56\times 10^{-7}$ & 2.03 & $1.56\times 10^{-6}$ & 1.94 \\
\midrule
$3[54]$-Sa & $1.00\times 10^{-2}$ & $2.42\times 10^{-5}$ & -- & $2.81\times 10^{-5}$ & -- & $1.37\times 10^{-3}$ & -- \\
 & $5.00\times 10^{-3}$ & $3.10\times 10^{-6}$ & 2.96 & $3.66\times 10^{-6}$ & 2.94 & $1.87\times 10^{-4}$ & 2.88 \\
 & $2.50\times 10^{-3}$ & $3.92\times 10^{-7}$ & 2.98 & $4.65\times 10^{-7}$ & 2.98 & $2.41\times 10^{-5}$ & 2.95 \\
 & $1.25\times 10^{-3}$ & $4.93\times 10^{-8}$ & 2.99 & $5.86\times 10^{-8}$ & 2.99 & $3.06\times 10^{-6}$ & 2.98 \\
 & $6.25\times 10^{-4}$ & $6.17\times 10^{-9}$ & 3.00 & $7.35\times 10^{-9}$ & 2.99 & $3.93\times 10^{-7}$ & 2.96 \\
\bottomrule
\end{tabular}

%% file: figures/study_2/convergence_table.tex
\small
\setlength{\tabcolsep}{3pt}
\begin{tabular}{@{}llrrrrrrr@{}}
\toprule
method & $\Delta t$ & $\nu_{\max,T}\Delta t$ & $E_U$ & $p_U$ & $E_f$ & $p_f$ & $E_Q$ & $p_Q$ \\
\midrule
$2[42]b$ & $2.00\times 10^{-2}$ & $6.91$ & $8.40\times 10^{-4}$ & -- & $7.03\times 10^{-4}$ & -- & $3.81\times 10^{-1}$ & -- \\
 & $1.00\times 10^{-2}$ & $3.46$ & $1.59\times 10^{-4}$ & 2.40 & $1.62\times 10^{-4}$ & 2.12 & $8.17\times 10^{-2}$ & 2.22 \\
 & $5.00\times 10^{-3}$ & $1.73$ & $3.50\times 10^{-5}$ & 2.18 & $4.07\times 10^{-5}$ & 2.00 & $1.84\times 10^{-2}$ & 2.15 \\
 & $2.50\times 10^{-3}$ & $0.865$ & $8.54\times 10^{-6}$ & 2.04 & $1.04\times 10^{-5}$ & 1.97 & $4.30\times 10^{-3}$ & 2.10 \\
 & $1.25\times 10^{-3}$ & $0.433$ & $2.12\times 10^{-6}$ & 2.01 & $2.62\times 10^{-6}$ & 1.99 & $1.03\times 10^{-3}$ & 2.07 \\
 & $6.25\times 10^{-4}$ & $0.216$ & $5.09\times 10^{-7}$ & 2.06 & $6.32\times 10^{-7}$ & 2.05 & $2.40\times 10^{-4}$ & 2.10 \\
\midrule
$3[54]$-Sa & $2.00\times 10^{-2}$ & $6.91$ & $7.71\times 10^{-4}$ & -- & $5.17\times 10^{-4}$ & -- & $9.25\times 10^{-2}$ & -- \\
 & $1.00\times 10^{-2}$ & $3.46$ & $1.17\times 10^{-4}$ & 2.72 & $8.18\times 10^{-5}$ & 2.66 & $2.77\times 10^{-2}$ & 1.74 \\
 & $5.00\times 10^{-3}$ & $1.73$ & $1.78\times 10^{-5}$ & 2.72 & $1.38\times 10^{-5}$ & 2.57 & $7.67\times 10^{-3}$ & 1.85 \\
 & $2.50\times 10^{-3}$ & $0.865$ & $2.81\times 10^{-6}$ & 2.66 & $2.47\times 10^{-6}$ & 2.48 & $1.81\times 10^{-3}$ & 2.09 \\
 & $1.25\times 10^{-3}$ & $0.433$ & $4.33\times 10^{-7}$ & 2.70 & $4.18\times 10^{-7}$ & 2.56 & $3.50\times 10^{-4}$ & 2.37 \\
 & $6.25\times 10^{-4}$ & $0.216$ & $6.17\times 10^{-8}$ & 2.81 & $6.32\times 10^{-8}$ & 2.73 & $5.64\times 10^{-5}$ & 2.63 \\
\bottomrule
\end{tabular}

%% file: figures/study_2/temporal_convergence_table.tex
\small
\setlength{\tabcolsep}{3pt}
\begin{tabular}{@{}llrrrrrrr@{}}
\toprule
method & $\Delta t$ & $\nu_{\max,T}\Delta t$ & $E_U$ & $p_U$ & $E_f$ & $p_f$ & $E_Q$ & $p_Q$ \\
\midrule
$2[42]b$ & $2.50\times 10^{-3}$ & $2.08$ & $8.69\times 10^{-6}$ & -- & $1.02\times 10^{-5}$ & -- & $1.08\times 10^{-2}$ & -- \\
 & $1.25\times 10^{-3}$ & $1.04$ & $2.18\times 10^{-6}$ & 1.99 & $2.64\times 10^{-6}$ & 1.95 & $2.53\times 10^{-3}$ & 2.09 \\
 & $6.25\times 10^{-4}$ & $0.519$ & $5.49\times 10^{-7}$ & 1.99 & $6.75\times 10^{-7}$ & 1.97 & $6.09\times 10^{-4}$ & 2.06 \\
 & $3.13\times 10^{-4}$ & $0.26$ & $1.38\times 10^{-7}$ & 2.00 & $1.70\times 10^{-7}$ & 1.99 & $1.49\times 10^{-4}$ & 2.04 \\
 & $1.56\times 10^{-4}$ & $0.13$ & $3.42\times 10^{-8}$ & 2.01 & $4.23\times 10^{-8}$ & 2.01 & $3.62\times 10^{-5}$ & 2.04 \\
\midrule
$3[54]$-Sa & $2.50\times 10^{-3}$ & $2.08$ & $2.19\times 10^{-6}$ & -- & $2.22\times 10^{-6}$ & -- & $4.35\times 10^{-3}$ & -- \\
 & $1.25\times 10^{-3}$ & $1.04$ & $4.99\times 10^{-7}$ & 2.13 & $5.35\times 10^{-7}$ & 2.06 & $1.09\times 10^{-3}$ & 2.00 \\
 & $6.25\times 10^{-4}$ & $0.519$ & $9.51\times 10^{-8}$ & 2.39 & $1.06\times 10^{-7}$ & 2.33 & $2.24\times 10^{-4}$ & 2.28 \\
 & $3.13\times 10^{-4}$ & $0.26$ & $1.63\times 10^{-8}$ & 2.54 & $1.83\times 10^{-8}$ & 2.54 & $3.87\times 10^{-5}$ & 2.53 \\
 & $1.56\times 10^{-4}$ & $0.13$ & $3.30\times 10^{-9}$ & 2.31 & $3.26\times 10^{-9}$ & 2.49 & $6.00\times 10^{-6}$ & 2.69 \\
\bottomrule
\end{tabular}

%% file: figures/study_3/convergence_table.tex
\small
\begin{tabular}{@{}lrrrrrr@{}}
\toprule
method & $N_x$ & $\nu_{\max,T}\Delta t$ & $E_U$ & $p_U$ & $E_f$ & $p_f$ \\
\midrule
$2[42]b$ & 32 & $1.35\times 10^{5}$ & $4.84\times 10^{-2}$ & -- & $3.29\times 10^{-2}$ & -- \\
 & 64 & $6.79\times 10^{4}$ & $2.16\times 10^{-2}$ & 1.17 & $1.40\times 10^{-2}$ & 1.23 \\
 & 128 & $3.40\times 10^{4}$ & $9.41\times 10^{-3}$ & 1.20 & $6.41\times 10^{-3}$ & 1.13 \\
 & 256 & $1.70\times 10^{4}$ & $5.40\times 10^{-3}$ & 0.80 & $3.58\times 10^{-3}$ & 0.84 \\
 & 512 & $8.50\times 10^{3}$ & $2.31\times 10^{-3}$ & 1.23 & $1.54\times 10^{-3}$ & 1.22 \\
\midrule
$3[54]$-Sa & 32 & $1.35\times 10^{5}$ & $4.82\times 10^{-2}$ & -- & $3.28\times 10^{-2}$ & -- \\
 & 64 & $6.79\times 10^{4}$ & $2.16\times 10^{-2}$ & 1.16 & $1.40\times 10^{-2}$ & 1.22 \\
 & 128 & $3.40\times 10^{4}$ & $9.37\times 10^{-3}$ & 1.21 & $6.38\times 10^{-3}$ & 1.14 \\
 & 256 & $1.70\times 10^{4}$ & $5.40\times 10^{-3}$ & 0.79 & $3.58\times 10^{-3}$ & 0.84 \\
 & 512 & $8.50\times 10^{3}$ & $2.30\times 10^{-3}$ & 1.23 & $1.54\times 10^{-3}$ & 1.22 \\
\bottomrule
\end{tabular}

%% file: figures/study_3/temporal_convergence_table.tex
\small
\begin{tabular}{@{}lrrrrrr@{}}
\toprule
method & $\Delta t$ & $\nu_{\max,T}\Delta t$ & $E_U$ & $p_U$ & $E_f$ & $p_f$ \\
\midrule
$2[42]b$ & $7.81\times 10^{-4}$ & $1.70\times 10^{4}$ & $1.36\times 10^{-4}$ & -- & $1.08\times 10^{-4}$ & -- \\
 & $3.91\times 10^{-4}$ & $8.50\times 10^{3}$ & $3.15\times 10^{-5}$ & 2.11 & $2.60\times 10^{-5}$ & 2.06 \\
 & $1.95\times 10^{-4}$ & $4.25\times 10^{3}$ & $7.23\times 10^{-6}$ & 2.13 & $6.25\times 10^{-6}$ & 2.06 \\
\midrule
$3[54]$-Sa & $7.81\times 10^{-4}$ & $1.70\times 10^{4}$ & $6.89\times 10^{-5}$ & -- & $4.42\times 10^{-5}$ & -- \\
 & $3.91\times 10^{-4}$ & $8.50\times 10^{3}$ & $7.17\times 10^{-6}$ & 3.26 & $4.65\times 10^{-6}$ & 3.25 \\
 & $1.95\times 10^{-4}$ & $4.25\times 10^{3}$ & $8.16\times 10^{-7}$ & 3.14 & $5.27\times 10^{-7}$ & 3.14 \\
\bottomrule
\end{tabular}

%% file: figures/study_4/effectivity_table.tex
\small
\begin{tabular}{@{}lrrrr@{}}
\toprule
method & $\Delta t$ & effectivity & estimator order & principal local order \\
\midrule
\multicolumn{5}{@{}l}{\emph{Smooth non-stiff}} \\
$2[42]b$ & $2.5\times 10^{-3}$ & 1.007 & -- & -- \\
 & $1.25\times 10^{-3}$ & 1.004 & 2.00 & 2.99 \\
 & $6.25\times 10^{-4}$ & 1.002 & 2.00 & 3.00 \\
\addlinespace[2pt]
$3[54]$-Sa & $2.5\times 10^{-3}$ & 0.990 & -- & -- \\
 & $1.25\times 10^{-3}$ & 0.995 & 2.99 & 4.00 \\
 & $6.25\times 10^{-4}$ & 0.997 & 2.99 & 4.00 \\
\midrule
\multicolumn{5}{@{}l}{\emph{Smooth stiff}} \\
$2[42]b$ & $2.5\times 10^{-3}$ & 0.937 & -- & -- \\
 & $1.25\times 10^{-3}$ & 0.961 & 1.99 & 2.73 \\
 & $6.25\times 10^{-4}$ & 0.978 & 1.99 & 2.85 \\
\addlinespace[2pt]
$3[54]$-Sa & $2.5\times 10^{-3}$ & 0.179 & -- & -- \\
 & $1.25\times 10^{-3}$ & 0.476 & 1.01 & 3.07 \\
 & $6.25\times 10^{-4}$ & 0.695 & 2.11 & 3.44 \\
\midrule
\multicolumn{5}{@{}l}{\emph{Shock profile}} \\
$2[42]b$ & $7.81\times 10^{-4}$ & 0.824 & -- & -- \\
 & $3.91\times 10^{-4}$ & 0.905 & 2.00 & 3.03 \\
 & $1.95\times 10^{-4}$ & 0.955 & 1.98 & 2.81 \\
\addlinespace[2pt]
$3[54]$-Sa & $7.81\times 10^{-4}$ & 0.639 & -- & -- \\
 & $3.91\times 10^{-4}$ & 0.788 & 2.66 & 4.04 \\
 & $1.95\times 10^{-4}$ & 0.899 & 2.79 & 4.07 \\
\bottomrule
\end{tabular}

%% file: figures/study_4/adaptivity.tex
\begin{tikzpicture}
\begin{groupplot}[
  group style={group size=2 by 1, horizontal sep=1.8cm},
  width=0.36\textwidth,
  height=0.3\textwidth,
  scale only axis,
  grid=major,
  tick label style={font=\fontsize{10.95}{12}\selectfont},
  label style={font=\fontsize{10.95}{12}\selectfont},
]
\nextgroupplot[
  xmin=0,
  xmax=0.6,
  ymin=3e3,
  ymax=1e5,
  xlabel={$t$},
  ylabel={$\nu_{\max}(t)\Delta t$},
  ymode=log,
  log basis y=10,
  legend style={
    at={(0.5,0.01)},
    anchor=south,
    draw=none,
    fill=white,
    fill opacity=1,
    text opacity=1,
    inner sep=2pt,
    font=\small,
  },
  legend columns=2,
]
\addplot[blue!70!black,very thick]
  table[x=time,y=nu_dt_adapt,col sep=comma]
  {figures/study_4/data/adaptivity_nprk2.csv};
\addlegendentry{$2[42]b$, adaptive}
\addplot[black,thick,dashed]
  table[x=time,y=nu_dt_cfl,col sep=comma]
  {figures/study_4/data/adaptivity_nprk2.csv};
\addlegendentry{Eulerian CFL $0.5$}
\addplot[red!75!black,very thick]
  table[x=time,y=nu_dt_adapt,col sep=comma]
  {figures/study_4/data/adaptivity_nprk3.csv};
\addlegendentry{$3[54]$-Sa, adaptive}
\addplot[black,densely dotted,forget plot] coordinates {(0.39,1e3) (0.39,2e5)};

\nextgroupplot[
  xmin=0,
  xmax=1,
  ymin=-0.6,
  xlabel={$x$},
  ylabel={$u_{\rm mix}$},
  legend style={
    at={(0.5,0.01)},
    anchor=south,
    draw=none,
    fill=white,
    fill opacity=1,
    text opacity=1,
    inner sep=1pt,
    font=\small,
  },
  legend columns=3,
]
\addplot[black,dashdotted,thick]
  table[x=x,y=u_nprk2_t0,col sep=comma]
  {figures/study_4/data/adaptivity_profiles.csv};
\addlegendentry{$t=0$}
\addplot[blue!70!black,thick]
  table[x=x,y=u_nprk2_t039,col sep=comma]
  {figures/study_4/data/adaptivity_profiles.csv};
\addlegendentry{$t\approx0.39$}
\addplot[red!75!black,very thick]
  table[x=x,y=u_nprk2_t06,col sep=comma]
  {figures/study_4/data/adaptivity_profiles.csv};
\addlegendentry{$t=0.6$}
\end{groupplot}
\end{tikzpicture}

%% file: figures/study_5/riemann.tex
\pgfplotstableread[col sep=comma]{figures/study_5/data/riemann_cx0.csv}\RiemannIndependent
\pgfplotstableread[col sep=comma]{figures/study_5/data/riemann_cx20.csv}\RiemannIntermediate
\pgfplotstableread[col sep=comma]{figures/study_5/data/riemann_cx2000.csv}\RiemannCommon
\begin{tikzpicture}
\begin{groupplot}[
  group style={group size=3 by 4, horizontal sep=0.72cm, vertical sep=0.42cm},
  width=0.26\textwidth,
  height=1.4in,
  scale only axis,
  xmin=0,
  xmax=1,
  xtick={0,0.5,1},
  grid=major,
  tick label style={font=\small},
  label style={font=\small},
  title style={font=\small},
]
\nextgroupplot[title={$C_x=0$}, ylabel={$n_a$}, xticklabels={}, ymin=0, ymax=0.65]
\addplot[blue!70!black, thick] table[x=x,y=n1] {\RiemannIndependent};
\addplot[red!75!black, thick] table[x=x,y=n2] {\RiemannIndependent};
\addplot[blue!70!black, dashed, thin] table[x=x,y=exact_n1] {\RiemannIndependent};
\addplot[red!75!black, dashed, thin] table[x=x,y=exact_n2] {\RiemannIndependent};
\nextgroupplot[title={$C_x=20$}, xticklabels={}, ymin=0, ymax=0.65]
\addplot[blue!70!black, thick] table[x=x,y=n1] {\RiemannIntermediate};
\addplot[red!75!black, thick] table[x=x,y=n2] {\RiemannIntermediate};
\nextgroupplot[title={$C_x=2000$}, xticklabels={}, ymin=0, ymax=0.65]
\addplot[blue!70!black, thick] table[x=x,y=n1] {\RiemannCommon};
\addplot[red!75!black, thick] table[x=x,y=n2] {\RiemannCommon};
\addplot[blue!70!black, dashed, thin] table[x=x,y=exact_n1] {\RiemannCommon};
\addplot[red!75!black, dashed, thin] table[x=x,y=exact_n2] {\RiemannCommon};

\nextgroupplot[ylabel={$u_a$}, xticklabels={}, ymin=-0.1, ymax=1.0]
\addplot[blue!70!black, thick] table[x=x,y=u1] {\RiemannIndependent};
\addplot[red!75!black, thick] table[x=x,y=u2] {\RiemannIndependent};
\addplot[blue!70!black, dashed, thin] table[x=x,y=exact_u1] {\RiemannIndependent};
\addplot[red!75!black, dashed, thin] table[x=x,y=exact_u2] {\RiemannIndependent};
\nextgroupplot[xticklabels={}, ymin=-0.1, ymax=1.0]
\addplot[blue!70!black, thick] table[x=x,y=u1] {\RiemannIntermediate};
\addplot[red!75!black, thick] table[x=x,y=u2] {\RiemannIntermediate};
\nextgroupplot[xticklabels={}, ymin=-0.1, ymax=1.0]
\addplot[blue!70!black, thick] table[x=x,y=u1] {\RiemannCommon};
\addplot[red!75!black, thick] table[x=x,y=u2] {\RiemannCommon};
\addplot[blue!70!black, dashed, thin] table[x=x,y=exact_u1] {\RiemannCommon};
\addplot[red!75!black, dashed, thin] table[x=x,y=exact_u2] {\RiemannCommon};

\nextgroupplot[ylabel={$\theta_a$}, xticklabels={}, ymin=0.2, ymax=2.5]
\addplot[blue!70!black, thick] table[x=x,y=theta1] {\RiemannIndependent};
\addplot[red!75!black, thick] table[x=x,y=theta2] {\RiemannIndependent};
\addplot[blue!70!black, dashed, thin] table[x=x,y=exact_theta1] {\RiemannIndependent};
\addplot[red!75!black, dashed, thin] table[x=x,y=exact_theta2] {\RiemannIndependent};
\nextgroupplot[xticklabels={}, ymin=0.2, ymax=2.5]
\addplot[blue!70!black, thick] table[x=x,y=theta1] {\RiemannIntermediate};
\addplot[red!75!black, thick] table[x=x,y=theta2] {\RiemannIntermediate};
\nextgroupplot[xticklabels={}, ymin=0.2, ymax=2.5]
\addplot[blue!70!black, thick] table[x=x,y=theta1] {\RiemannCommon};
\addplot[red!75!black, thick] table[x=x,y=theta2] {\RiemannCommon};
\addplot[blue!70!black, dashed, thin] table[x=x,y=exact_theta1] {\RiemannCommon};
\addplot[red!75!black, dashed, thin] table[x=x,y=exact_theta2] {\RiemannCommon};

\nextgroupplot[ylabel={$Q_a$}, xlabel={$x$}, ymin=-0.015, ymax=0.015]
\addplot[blue!70!black, thick] table[x=x,y=Q1] {\RiemannIndependent};
\addplot[red!75!black, thick] table[x=x,y=Q2] {\RiemannIndependent};
\addplot[blue!70!black, dashed, thin] table[x=x,y=exact_Q1] {\RiemannIndependent};
\addplot[red!75!black, dashed, thin] table[x=x,y=exact_Q2] {\RiemannIndependent};
\nextgroupplot[xlabel={$x$}, ymin=-0.015, ymax=0.015]
\addplot[blue!70!black, thick] table[x=x,y=Q1] {\RiemannIntermediate};
\addplot[red!75!black, thick] table[x=x,y=Q2] {\RiemannIntermediate};
\nextgroupplot[xlabel={$x$}, ymin=-0.015, ymax=0.015]
\addplot[blue!70!black, thick] table[x=x,y=Q1] {\RiemannCommon};
\addplot[red!75!black, thick] table[x=x,y=Q2] {\RiemannCommon};
\addplot[blue!70!black, dashed, thin] table[x=x,y=exact_Q1] {\RiemannCommon};
\addplot[red!75!black, dashed, thin] table[x=x,y=exact_Q2] {\RiemannCommon};
\end{groupplot}
\end{tikzpicture}

%% file: figures/study_6/stationary_shock.tex
\pgfplotstableread[col sep=comma]{figures/study_6/data/macroscopic_profiles.csv}\ShockProfile
\begin{tikzpicture}
\begin{groupplot}[
  group style={group size=2 by 2, horizontal sep=1.6cm, vertical sep=0.65cm},
  width=0.39\textwidth,
  height=1.6in,
  scale only axis,
  xmin=-1,
  xmax=1,
  xtick={-1,0,1},
  grid=major,
  tick label style={font=\small},
  label style={font=\fontsize{10.95}{12}\selectfont},
]
\nextgroupplot[ylabel={$n_a$}, legend style={font=\small, draw=none, fill=white, fill opacity=0.85, at={(0.03,0.97)}, anchor=north west}, ymin=0, ymax=1.6]
\addplot[blue!70!black, thick] table[x=x_centered,y=n1] {\ShockProfile};
\addlegendentry{species 1}
\addplot[red!75!black, thick, dashed] table[x=x_centered,y=n2] {\ShockProfile};
\addlegendentry{species 2}

\nextgroupplot[ylabel={$u_a$}, ymin=1.4, ymax=2.7]
\addplot[blue!70!black, thick] table[x=x_centered,y=u1] {\ShockProfile};
\addplot[red!75!black, thick, dashed] table[x=x_centered,y=u2] {\ShockProfile};

\nextgroupplot[ylabel={$\theta_a$}, xlabel={$x-x_s$}, ymin=0.8, ymax=3.7]
\addplot[blue!70!black, thick] table[x=x_centered,y=theta1] {\ShockProfile};
\addplot[red!75!black, thick, dashed] table[x=x_centered,y=theta2] {\ShockProfile};

\nextgroupplot[ylabel={$Q_a$}, xlabel={$x-x_s$}, ymin=-0.95, ymax=0.05]
\addplot[blue!70!black, thick] table[x=x_centered,y=Q1] {\ShockProfile};
\addplot[red!75!black, thick, dashed] table[x=x_centered,y=Q2] {\ShockProfile};
\end{groupplot}
\end{tikzpicture}

%% file: figures/appendix/nprk354_embedded_pareto.tex
\begin{tikzpicture}
\begin{axis}[
  scale only axis,
  width=0.62\linewidth, height=0.29\linewidth,
  axis lines=left,
  tick align=outside,
  line width=0.7pt,
  tick style={black},
  ticklabel style={font=\small},
  label style={font=\small},
  grid=major,
  grid style={gray!20},
  xlabel={$\mathcal J_{\rm err}(\vartheta)$},
  ylabel={$\delta_{\rm stab}(\vartheta)$},
  xmin=6.30, xmax=7.65,
  ymin=0.15, ymax=1.8,
  legend style={font=\small, draw=none, fill=none, at={(0.98,0.97)}, anchor=north east},
  legend cell align=left,
]
\addplot[orange, line width=6pt, opacity=0.30, line cap=round]
  table[col sep=comma,x=J_error,y=stability_excess] {figures/appendix/nprk354_embedded_pareto_front.csv};
\addlegendentry{$\vartheta\in[\vartheta_{\rm err},7/18]$}
\addplot[blue, line width=2.6pt, opacity=0.45, line cap=round]
  table[col sep=comma,x=J_error,y=stability_excess] {figures/appendix/nprk354_embedded_nonnegative.csv};
\addlegendentry{nonnegative weights}
\addplot[black, line width=0.7pt]
  table[col sep=comma,x=J_error,y=stability_excess] {figures/appendix/nprk354_embedded_astable.csv};
\addlegendentry{A-stable family $\Theta_A$}
\addplot[only marks, mark=*, mark size=2.4pt, orange, forget plot] coordinates {(6.3400574,0.48701171)};
\node[anchor=west, font=\small] at (axis cs:6.345,0.54) {$\vartheta_\star=\vartheta_{\rm err}\approx0.105$};
\addplot[only marks, mark=square*, mark size=1.8pt, black, forget plot] coordinates {(7.5932736,0.2016521)};
\node[anchor=south east, font=\small] at (axis cs:7.59,0.215) {$7/18$};
\addplot[only marks, mark=triangle*, mark size=2.2pt, gray, forget plot] coordinates {(6.3684523,0.80277564)};
\node[anchor=west, font=\small] at (axis cs:6.38,0.80) {$\vartheta=0$};
\addplot[only marks, mark=triangle*, mark size=2.2pt, gray, forget plot] coordinates {(6.4836376,1.7172755)};
\node[anchor=west, font=\small] at (axis cs:6.49,1.70) {$-2/9$};
\end{axis}
\end{tikzpicture}